\documentclass[10pt]{amsart}

\usepackage{amssymb,amscd,amsthm, verbatim,amsmath,color,fancyhdr, mathrsfs}
\usepackage{graphicx}
\usepackage{turnstile}

\usepackage[letterpaper, left=2.5cm, right=2.5cm, top=2.5cm,
bottom=2.5cm]{geometry}

\newtheorem{thm}{Theorem}[section]

\newtheorem{theorem}{Theorem}[section]

\newtheorem{lem}[thm]{Lemma}
\newtheorem{rem}[thm]{Remark}

\def\beqq{\begin{eqnarray*}}
\def\eeqq{\end{eqnarray*}}
\def\be{\begin{enumerate}}
\def\ee{\end{enumerate}}

\def\finpr{\hfill \hbox{
\vrule height 1.453ex  width 0.093ex  depth 0ex
\vrule height 1.5ex  width 1.3ex  depth -1.407ex\kern-0.1ex
\vrule height 1.453ex  width 0.093ex  depth 0ex\kern-1.35ex
\vrule height 0.093ex  width 1.3ex  depth 0ex}}

\title[Blow-Up Bounds for 3D Navier--Stokes Flows]{%
Algebraic-to-Exponential Blow-Up Bounds
for Three-Dimensional Navier--Stokes Flows
in Nonhomogeneous Lei--Lin--Gevrey Spaces}

\author{Lotfi Jlali}
\address{Department of Mathematics and Statistics, College of Science, Imam Mohammad Ibn Saud Islamic University (IMSIU) Riyadh 11432, Saudi Arabia}
\email{Lmjlali@imamu.edu.sa}

\makeatletter
\@namedef{subjclassname@2020}{%
  \textup{2020} Mathematics Subject Classification}
\makeatother

\subjclass[2020]{Primary 35Q30; Secondary 35B44, 76D05.}
\keywords{Navier-Stokes Equations, global solution, local solution, Lei-Lin Gevrey space}

\date{\today}

\begin{document}
\maketitle

\begin{abstract}
In this paper, we investigate the finite-time blow-up behavior of maximal 
solutions to the three-dimensional incompressible Navier--Stokes equations in 
nonhomogeneous Lei--Lin--Gevrey spaces $\mathcal{X}_{a,\gamma}^{-1,\rho}
(\mathbb{R}^3)$, where $a>0$, $\gamma\in(0,1)$, and $\rho\geq-1$. We first 
establish a blow-up criterion in the underlying functional space and
prove that finite-time blow-up necessarily implies the divergence of a suitable 
time integral involving a Gevrey norm. We then derive an explicit algebraic 
lower bound for the nonhomogeneous Fourier norm $\mathcal{X}^{0,\rho+1}$, 
describing its growth as the solution approaches its finite
maximal existence time. Furthermore, under the additional assumption that the 
initial velocity belongs to $L^2(\mathbb{R}^3)$, we establish an exponential-
type lower bound in the original nonhomogeneous Lei--Lin--Gevrey space. Our 
approach combines nonlinear Fourier estimates, nonhomogeneous interpolation 
inequalities, energy estimates, and the power-series expansion
of the Gevrey weight. In particular, the algebraic lower bound,
together with the Gevrey structure, leads to an exponential
growth constraint as the maximal existence time is approached.
These results provide a quantitative description of possible
finite-time blow-up in nonhomogeneous Fourier--Gevrey spaces
for the three-dimensional Navier--Stokes equations.
\end{abstract}
\section{Introduction}
We study the three-dimensional incompressible Navier--Stokes equations
\begin{equation}\label{NS}
\left\{
\begin{aligned}
&\partial_t u-\mu\Delta u+u\cdot\nabla u+\nabla p=0,
&& (t,x)\in\mathbb{R}^{+}\times\mathbb{R}^{3},\\
&\operatorname{div}u=0,
&& (t,x)\in\mathbb{R}^{+}\times\mathbb{R}^{3},\\
&u(0,x)=u^{0}(x),
&& x\in\mathbb{R}^{3},
\end{aligned}
\right.
\end{equation}  
where $u=u(t,x)\in\mathbb{R}^{3}$ denotes the velocity field, $p=p(t,x)
\in\mathbb{R}$ is the pressure, $\mu>0$ is the kinematic viscosity, and $u^{0}$ 
is the initial velocity field.The initial velocity $u^{0}$ is assumed to be 
divergence-free. Under suitable regularity assumptions, the pressure $p$ is 
determined up to an additive function of time.

The three-dimensional incompressible Navier--Stokes equations constitute a 
fundamental mathematical model for the motion of viscous incompressible fluids. 
Despite substantial progress in their mathematical analysis 
\cite{BCD,L34,FK64}, the global regularity of strong solutions arising from 
arbitrary smooth initial data remains a major open problem. In particular, 
understanding the behavior of maximal solutions near a possible finite blow-up 
time is a central question in the theory of nonlinear partial differential 
equations.

An important aspect of this problem is the derivation of quantitative estimates
describing the growth of solutions as their maximal existence time is 
approached. Various regularity and blow-up criteria have been established in 
Sobolev and related functional spaces \cite{P59,S62,ESS03}. In particular, 
Benameur \cite{B10} obtained quantitative lower bounds for maximal solutions of 
the three-dimensional Navier--Stokes equations. Such estimates provide 
information beyond the mere divergence of solution norms and contribute to a 
more precise description of possible finite-time singularities.

The study of Gevrey regularity provides another important approach to the 
Navier--Stokes equations. The pioneering work of Foias and Temam \cite{FT89} 
established fundamental Gevrey regularity properties of Navier--Stokes 
solutions. Subsequently, Gevrey techniques have been used to investigate 
analyticity, regularity, and the behavior of solutions near a possible
finite maximal existence time. In particular, Benameur \cite{B14} established 
exponential-type lower bounds for maximal solutions in Sobolev--Gevrey spaces 
with regularity index $s>3/2$. This result was subsequently extended by 
Benameur and Jlali \cite{BJ16} to the lower regularity index $s=1$, thereby 
weakening the Sobolev regularity requirement for obtaining exponential-type 
blow-up estimates. These developments highlight the role of exponential
Fourier weights in the quantitative analysis of finite-time blow-up.
 
Fourier-based functional spaces provide a complementary framework for studying 
the Navier--Stokes equations. Lei and Lin \cite{LL11} introduced the critical 
space
$$
\mathcal{X}^{-1}(\mathbb{R}^{3})=\left\{f\in\mathcal{S}'(\mathbb{R}^{3})\,;\quad
\widehat{f}\in L^1_{\mathrm{loc}}(\mathbb{R}^{3}),\quad\int_{\mathbb{R}^{3}}
|\xi|^{-1}|\widehat{f}(\xi)|\,d\xi<\infty\right\}
$$
and established global well-posedness for sufficiently small divergence-free 
initial data in this space. Their result demonstrated the effectiveness of 
Fourier-based estimates in the study of the three-dimensional Navier--Stokes 
equations and provided a useful framework for subsequent investigations of 
regularity, stability, and blow-up phenomena.

Further developments have focused on long-time behavior, stability, and 
finite-time blow-up in Fourier and Gevrey-type spaces. In particular, Benameur 
\cite{B15} investigated the long-time decay of global solutions to the three-
dimensional Navier--Stokes equations in the critical Lei--Lin space. In a 
related direction, Selmi and Benameur \cite{SB20} studied the blow-up behavior 
of maximal solutions to the three-dimensional magnetohydrodynamic system in 
homogeneous Lei--Lin--Gevrey spaces and established an exponential-type blow-up 
profile. More recently, Jlali \cite{L25} and Jlali and Alazman \cite{LI25} 
investigated finite-time blow-up phenomena for modified convective Brinkman--
Forchheimer equations in nonhomogeneous Sobolev--Gevrey spaces, obtaining 
quantitative blow-up estimates, including exponential-type results.

These results motivate the study of quantitative blow-up estimates for the three-
dimensional Navier--Stokes equations in nonhomogeneous Lei--Lin--Gevrey spaces.

Let $a>0$, $\gamma\in(0,1)$, and $\rho_1,\rho_2\in\mathbb R$. We define
$$
\mathcal X_{a,\gamma}^{\rho_1,\rho_2}(\mathbb R^3)
=
\left\{
f\in\mathcal S'(\mathbb R^3):
\widehat f\in L^1_{\mathrm{loc}}(\mathbb R^3),\
\|f\|_{\mathcal X_{a,\gamma}^{\rho_1,\rho_2}}<\infty
\right\},
$$
where
$$
\|f\|_{\mathcal X_{a,\gamma}^{\rho_1,\rho_2}}
=
\int_{\mathbb R^3}
\bigl(|\xi|^{\rho_1}+|\xi|^{\rho_2}\bigr)
e^{a|\xi|^\gamma}|\widehat f(\xi)|\,d\xi.
$$
We write $\mathcal X^{\rho_1,\rho_2}$ for the corresponding space with $a=0$.

The Fourier weight in the above definition yields the following
properties of the nonhomogeneous Lei--Lin--Gevrey spaces.

\begin{enumerate}
\item For $\rho_1\leq0$ and every $\rho_2\in\mathbb R$, $\mathcal X_{a,\gamma}^{\rho_1,\rho_2}(\mathbb R^3)$ is a Banach space and embeds continuously into $C_b^\infty(\mathbb R^3)$. Completeness follows from the weighted $L^1$ representation. The embedding follows by Fourier inversion, since the weight
controls $|\xi|^m$ for each integer $m\geq0$.

\item For $\rho_2\geq0$ and
$f,g\in\mathcal X_{a,\gamma}^{0,\rho_2}(\mathbb R^3)$,
$$
\|fg\|_{\mathcal X_{a,\gamma}^{0,\rho_2}}
\leq C_{\rho_2}
\|f\|_{\mathcal X_{a,\gamma}^{0,\rho_2}}
\|g\|_{\mathcal X_{a,\gamma}^{0,\rho_2}},
$$
where $C_{\rho_2}\geq1$ may depend on the Fourier transform normalization. 
Indeed, the Fourier convolution formula applies with the weight bounds
$$
\begin{aligned}
|\eta+\zeta|^\gamma
&\leq |\eta|^\gamma+|\zeta|^\gamma,\\
1+|\eta+\zeta|^{\rho_2}
&\leq 2^{\rho_2}(1+|\eta|^{\rho_2})(1+|\zeta|^{\rho_2}).
\end{aligned}
$$
Thus $\mathcal X_{a,\gamma}^{0,\rho_2}$ is a Banach algebra under pointwise 
multiplication with the equivalent norm $C_{\rho_2}\|\cdot\|_{\mathcal X_{a,
\gamma}^{0,\rho_2}}$.

\item If $\rho\geq-1$ and $0<a_1<a_2$, comparison of the exponential weights gives the continuous embedding
$$
\mathcal X_{a_2,\gamma}^{-1,\rho}
\hookrightarrow \mathcal X_{a_1,\gamma}^{-1,\rho},
\qquad
\|f\|_{\mathcal X_{a_1,\gamma}^{-1,\rho}}
\leq \|f\|_{\mathcal X_{a_2,\gamma}^{-1,\rho}}.
$$
\end{enumerate}

An interpolation inequality bounds an intermediate norm by
$$
\|f\|_{Y_\theta}
\leq C_\theta\|f\|_{Y_0}^{1-\theta}\|f\|_{Y_1}^{\theta},
\qquad f\in Y_0\cap Y_1,\quad 0<\theta<1,
$$
where $Y_0$ and $Y_1$ are contained in a common ambient space and $C_\theta$ is 
independent of $f$. In our setting, the Cauchy--Schwarz inequality gives
$$
\|f\|_{\mathcal X_{a,\gamma}^{0,\rho+1}}^2
\leq
\|f\|_{\mathcal X_{a,\gamma}^{-1,\rho}}
\|f\|_{\mathcal X_{a,\gamma}^{1,\rho+2}}
$$
for $\rho\geq-1$ and $f\in\mathcal X_{a,\gamma}^{-1,\rho}
\cap\mathcal X_{a,\gamma}^{1,\rho+2}$.

For $\rho\geq-1$, the blow-up criteria and the algebraic lower bound hold for 
divergence-free initial data in $\mathcal X_{a,\gamma}^{-1,\rho}(\mathbb R^3)$.
To prove the exponential lower bound, we additionally assume that
$u^0\in L^2(\mathbb R^3)$ and use the energy estimate $\|u(t)\|_{L^2}\leq\|u^0\|_{L^2}$.

With this notation in place, we recall two results on global solutions in the 
nonhomogeneous setting. Jlali \cite{JL21} proved that, for $\rho\geq-1$, global 
solutions in $\mathcal C([0,\infty);\mathcal X^{-1,\rho}(\mathbb R^3))$
decay to zero in $\mathcal X^{-1,\rho}(\mathbb R^3)$ as $t\to\infty$. The 
corresponding Gevrey framework also admits global solutions for sufficiently 
small initial data, as shown in the following result from \cite{JL26}.

\begin{theorem}\label{theo3}
Let $\rho\geq-1$, $a>0$, and $\gamma\in(0,1)$. Assume that $u^0\in\mathcal X_{a,
\gamma}^{-1,\rho}(\mathbb R^3)$ is divergence-free and satisfies
$$
\|u^{0}\|_{\mathcal{X}_{a,\gamma}^{-1,\rho}} <\frac{\mu}{2^{\rho+3}}.
$$
Then the system \eqref{NS} admits a unique global solution
$$
u\in\mathcal{C}\bigl([0,\infty);\mathcal{X}_{a,\gamma}^{-1,\rho}(\mathbb{R}^{3})
\bigr)\cap L^{1}\bigl((0,\infty);\mathcal{X}_{a,\gamma}^{1,\rho+2}(\mathbb{R}
^{3})\bigr).
$$
Moreover, this solution satisfies
$$
\begin{aligned}
&\|u(t)\|_{\mathcal{X}_{a,\gamma}^{-1,\rho}}
+\frac{\mu}{2}
\int_{0}^{t}
\|\Delta u(\tau)\|_{\mathcal{X}_{a,\gamma}^{-1,\rho}}
\,d\tau
\leq
\|u^{0}\|_{\mathcal{X}_{a,\gamma}^{-1,\rho}},
\qquad t\geq0.
\end{aligned}
$$
\end{theorem}

The preceding results concern global solutions in the nonhomogeneous setting. 
Here we ask how fast the norms of a maximal solution must grow if its maximal 
existence time $T^*$ is finite. The following theorem gives two blow-up criteria 
and two quantitative lower bounds.

\begin{theorem}\label{Bound}
Let $a>0$, $\gamma\in(0,1)$, and $\rho\geq-1$. Let $u^{0}\in\mathcal{X}_{a,
\gamma}^{-1,\rho}(\mathbb{R}^{3})$ be divergence-free, and let
$$
u\in\mathcal{C}\bigl(
[0,T^{*}),
\mathcal{X}_{a,\gamma}^{-1,\rho}(\mathbb{R}^{3})
\bigr)
$$
be the corresponding unique maximal solution of the system \eqref{NS}, 
constructed in \cite{JL26}. Assume that $T^{*}<\infty$. Then the following 
assertions hold:

\begin{enumerate}
\renewcommand{\labelenumi}{(\roman{enumi})}

\item
The solution blows up in $\mathcal{X}_{a,\gamma}^{-1,\rho}(\mathbb{R}^{3})$
in the sense that
$$
\limsup_{t\nearrow T^{*}}
\|u(t)\|_{\mathcal{X}_{a,\gamma}^{-1,\rho}}
=+\infty.
$$

\item
The following integral blow-up criterion holds:
$$
\int_{0}^{T^{*}}
\|u(t)\|_{\mathcal{X}_{a\gamma,\gamma}^{0,\rho+1}}^{2}
\,dt=+\infty.
$$

\item
For every $t\in[0,T^{*})$, we have
$$
\|u(t)\|_{\mathcal{X}^{0,\rho+1}}
\geq
\frac{\sqrt{\mu}}{2^{\rho+4}}
\frac{1}{\sqrt{T^{*}-t}}.
$$

\item
Assume, in addition, that $u^{0}\in L^{2}(\mathbb{R}^{3})$. Then there exists 
$t_1\in[0,T^{*})$ such that, for every $t\in[t_1,T^{*})$,
\begin{equation*}
\begin{aligned}
\|u(t)\|_{\mathcal{X}_{a,\gamma}^{-1,\rho}}
\geq{}&
\frac{A_{\mu,\rho}(u^0)^{\frac{1}{2\rho+5}}}{2(T^{*}-t)^{\frac{1}{2(2\rho+5)}}}
\exp\left(\frac{a A_{\mu,\rho}(u^0)^{\frac{2\gamma}{2\rho+5}}}{(T^{*}-t)^{\frac{\gamma}
{2\rho+5}}}\right),
\end{aligned}
\end{equation*}
where
$$
A_{\mu,\rho}(u^0)
=
\frac{\sqrt{\mu}}
{2^{\rho+4}M_\rho(u^0)}
$$
and
$$
\begin{aligned}
M_\rho(u^0)
={}&
2\left(
\sqrt{\frac{4\pi}{3}}
+
\max\left\{
1,\sqrt{\frac{4\pi}{2\rho+5}}
\right\}
\right)
\max\left\{
1,\|u^0\|_{L^2}
\right\}.
\end{aligned}
$$
\end{enumerate}
\end{theorem}

For $\rho>-1$, the nonhomogeneous Lei--Lin--Gevrey norm combines two distinct 
Fourier weights,
$$
|\xi|^{-1}e^{a|\xi|^{\gamma}}
\qquad\text{and}\qquad
|\xi|^{\rho}e^{a|\xi|^{\gamma}}.
$$
Expanding the Gevrey factor as
$$
e^{a|\xi|^{\gamma}}
=
\sum_{k=0}^{\infty}
\frac{a^{k}}{k!}|\xi|^{k\gamma}
$$
gives two families of Fourier indices,
$$
k\gamma-1
\qquad\text{and}\qquad
k\gamma+\rho,
\qquad k=0,1,2,\ldots.
$$
At the endpoint $\rho=-1$, the two families coincide. To prove the exponential 
lower bound in part~(iv), we use the $L^2$ energy estimate and interpolation to 
transfer the algebraic lower bound in part~(iii) to higher-order Fourier norms. 
We then sum the resulting estimates for the indices $k\gamma-1$ in the Gevrey 
expansion.
\section{Preliminary Results}

We collect the estimates in nonhomogeneous Lei--Lin--Gevrey spaces
used in the proofs of the main results.
\begin{lem}\label{lem:product1}
Let $a>0$, $\gamma\in(0,1)$, and $\rho\geq-1$. For all $u$ and $v$
for which the norms on the right-hand side are finite, we have
\begin{equation*}
\|u \otimes v\|_{\mathcal{X}_{a,\gamma}^{0,\rho+1}}
\leq  2^{\rho+4} \|u\|_{\mathcal{X}_{a,\gamma}^{-1,\rho}}^{1/2} \|\Delta u\|
_{\mathcal{X}_{a,\gamma}^{-1,\rho}}^{1/2} \|v\|_{\mathcal{X}_{a,\gamma}
^{-1,\rho}}^{1/2} \|\Delta v\|_{\mathcal{X}_{a,\gamma}^{-1,\rho}}^{1/2}.
\end{equation*}
In particular,
\begin{equation}\label{lem1:eq2}
\|u\otimes u\|_{\mathcal{X}_{a,\gamma}^{0,\rho+1}} \leq 2^{\rho+4}\|u\|
_{\mathcal{X}_{a,\gamma}^{-1,\rho}}\|\Delta u\|_{\mathcal{X}_{a,\gamma}
^{-1,\rho}}.
\end{equation}
\end{lem}
\begin{proof}
Starting from the definition of the $\mathcal{X}_{a,\gamma}^{0,\rho+1}$ norm, we 
have
\begin{eqnarray*}
\|u\otimes v\|_{\mathcal{X}_{a,\gamma}^{0,\rho+1}} &=&
\int_{\mathbb{R}^3}(1+|\xi|^{\rho+1}) e^{a|\xi|^\gamma} |\widehat{uv}(\xi)|
\,d\xi\\
&\leq& \int_{\mathbb{R}^3} (1+|\xi|^{\rho+1}) e^{a|\xi|^\gamma}\int_{\mathbb{R}
^3}|\widehat {u}(\xi-\eta)||\widehat {v}(\eta)|\,d\eta\,d\xi.
\end{eqnarray*}
Since $0<\gamma<1$, we have
$$
e^{a|\xi|^\gamma} \leq e^{a|\xi-\eta|^\gamma} e^{a|\eta|^\gamma}.
$$
Moreover, for every $r\geq0$,
\begin{equation}\label{eq:lemma21}
1+|\xi|^r \leq 2^r \left( 1+\max\{|\xi-\eta|^r,|\eta|^r\}\right).
\end{equation}
Taking $r=\rho+1$ and splitting the domain of integration into $\{|\eta|\leq|\xi-
\eta|\}$ and $\{|\xi-\eta|\leq|\eta|\}$, we obtain
\begin{eqnarray*}
\|u\otimes v\|_{\mathcal{X}_{a,\gamma}^{0,\rho+1}} &\leq & 
2^{\rho+1}\int_{\mathbb{R}^3}\int_{|\eta|
\leq|\xi-\eta|}(1+|\xi-\eta|^{\rho+1}) e^{a|\xi-\eta|^\gamma} |\widehat {u}(\xi-
\eta)|e^{a|\eta|^\gamma} |\widehat {v}(\eta)| \,d\eta\,d\xi\\
&& \quad+ 2^{\rho+1}\int_{\mathbb{R}^3}\int_{|\xi-\eta|\leq|\eta|}e^{a|\xi-\eta|
^\gamma}|\widehat {u}(\xi-\eta)|(1+|\eta|^{\rho+1})e^{a|\eta|^\gamma}|\widehat 
{v}(\eta)|\,d\eta\,d\xi.
\end{eqnarray*}
Set
$$
U_1(\xi) =(1+|\xi|^{\rho+1})e^{a|\xi|^\gamma} |\widehat {u}(\xi)|,
\qquad U_2(\xi) = e^{a|\xi|^\gamma}|\widehat {u}(\xi)|,
$$
and define $V_1$ and $V_2$ similarly. Then
$$
\|u\otimes v\|_{\mathcal{X}_{a,\gamma}^{0,\rho+1}} \leq 2^{\rho+1}\left(\|
U_1*V_2\|_{L^1}+\|U_2*V_1\|_{L^1}\right).
$$
By Young's convolution inequality,
\begin{eqnarray*}
\|u\otimes v\|_{\mathcal{X}_{a,\gamma}^{0,\rho+1}} &\leq & 2^{\rho+1}\left(\|
U_1\|_{L^1}\|V_2\|_{L^1}
+\|U_2\|_{L^1}\|V_1\|_{L^1}\right)\\
&\leq & 2^{\rho+1}\left(\|u\|_{\mathcal{X}_{a,\gamma}^{0,\rho+1}}\|v\|
_{\mathcal{X}_{a,\gamma}^{0}}+\|v\|_{\mathcal{X}_{a,\gamma}^{0,\rho+1}}\|u\|
_{\mathcal{X}_{a,\gamma}^{0}}\right) \\
&\leq & 2^{\rho+2}\|u\|_{\mathcal{X}_{a,\gamma}^{0,\rho+1}}\|v\|_{\mathcal{X}_{a,
\gamma}^{0,\rho+1}}.
\end{eqnarray*}
On the other hand,
$$
\|f\|_{\mathcal{X}_{a,\gamma}^{0,\rho+1}} =\|f\|_{\mathcal{X}_{a,\gamma}^{0}}+\|
f\|_{\mathcal{X}_{a,\gamma}^{\rho+1}}.
$$
By the Cauchy-Schwarz inequality,
$$
\|f\|_{\mathcal{X}_{a,\gamma}^{0}}\leq\|f\|_{\mathcal{X}_{a,\gamma}^{-1}}^{1/2}
\|\Delta f\|_{\mathcal{X}_{a,\gamma}^{-1}}^{1/2}
\leq\|f\|_{\mathcal{X}_{a,\gamma}^{-1,\rho }}^{1/2}\|\Delta f\|_{\mathcal{X}_{a,
\gamma}^{-1,\rho }}^{1/2},
$$
and
$$
\|f\|_{\mathcal{X}_{a,\gamma}^{\rho+1}} \leq\|f\|_{\mathcal{X}_{a,\gamma}^{\rho}}
^{1/2}\|\Delta f\|_{\mathcal{X}_{a,\gamma}^{\rho}}^{1/2}
\leq\|f\|_{\mathcal{X}_{a,\gamma}^{-1,\rho}}^{1/2}\|\Delta f\|_{\mathcal{X}_{a,
\gamma}^{-1,\rho}}^{1/2}.
$$
Consequently,
$$
\|f\|_{\mathcal{X}_{a,\gamma}^{0,\rho+1}} \leq 2\|f\|_{\mathcal{X}_{a,\gamma}
^{-1,\rho}}^{1/2}
\|\Delta f\|_{\mathcal{X}_{a,\gamma}^{-1,\rho}}^{1/2}.
$$
Applying this estimate to both $u$ and $v$ yields
\begin{eqnarray*}
\|u \otimes v\|_{\mathcal{X}_{a,\gamma}^{0,\rho+1}} \leq 2^{\rho+4}\|u\|
_{\mathcal{X}_{a,\gamma}^{-1,\rho}}^{1/2} \|\Delta u\|_{\mathcal{X}_{a,\gamma}
^{-1,\rho}}^{1/2} \|v\|_{\mathcal{X}_{a,\gamma}^{-1,\rho}}^{1/2}\|\Delta v\|
_{\mathcal{X}_{a,\gamma}^{-1,\rho}}^{1/2}.
\end{eqnarray*}
Taking $v=u$ gives \eqref{lem1:eq2}, and the proof is complete.
\end{proof}
 The next estimate allows us to separate the Gevrey parameters in the nonlinear 
term.
\begin{lem}\label{lem:product2}
Let $a>0$, $\gamma\in(0,1)$, and $\rho\geq-1$. Let $u$ and $v$ be divergence-free 
vector fields such that the quantities below are finite. Then
\begin{align}
\|u\cdot\nabla v\|_{\mathcal{X}_{a,\gamma}^{-1,\rho}}
&\leq 2^{\rho+1}
\Big(\|u\|_{\mathcal{X}_{a,\gamma}^{0,\rho+1}}\|v\|_{\mathcal{X}_{a\gamma,\gamma}
^{0,\rho+1}}+ \|u\|_{\mathcal{X}_{a\gamma,\gamma}^{0,\rho+1}}\|v\|_{\mathcal{X}
_{a,\gamma}^{0,\rho+1}}\Big).
\label{lem2:eq1}
\end{align}
Consequently,
\begin{align}
\|u\cdot\nabla v\|_{\mathcal{X}_{a,\gamma}^{-1,\rho}}
\leq2^{\rho+2}
\Big(&\|u\|_{\mathcal{X}_{a,\gamma}^{-1,\rho}}^{1/2}\|\Delta u\|_{\mathcal{X}_{a,
\gamma}^{-1,\rho}}^{1/2}\|v\|_{\mathcal{X}_{a\gamma,\gamma}^{0,\rho+1}}+\|u\|
_{\mathcal{X}_{a\gamma, \gamma}^{0,\rho+1}}\|v\|_{\mathcal{X}_{a,\gamma}
^{-1,\rho}}^{1/2}\|\Delta v\|_{\mathcal{X}_{a, \gamma}^{-1,\rho}}^{1/2}\Big).
\label{lem2:eq2}
\end{align}
\end{lem}
\begin{proof}
By density, it suffices to prove \eqref{lem2:eq1} for divergence-free vector 
fields $u$ and $v$ in $\bigl(\mathcal{F}^{-1}(\mathcal{D}(\mathbb{R}^3))
\bigr)^3$. Since $\operatorname{div}u=0$, we have
$$
u\cdot\nabla v=\operatorname{div}(u\otimes v),
$$
and therefore
$$
\|u\cdot\nabla v\|_{\mathcal{X}_{a,\gamma}^{-1,\rho}} \leq\|u\otimes v\|
_{\mathcal{X}_{a, \gamma}^{0,\rho+1}}.
$$
By definition,
\begin{align*}
\|u\otimes v\|_{\mathcal{X}_{a,\gamma}^{0,\rho+1}}
\leq \int_{\mathbb{R}^{3}}(1+|\xi|^{\rho+1})e^{a|\xi|^\gamma}\int_{\mathbb{R}
^{3}}|\widehat {u}(\xi-\eta)| |\widehat {v}(\eta)|\,d\eta\,d\xi.
\end{align*}
We shall use the following refined estimate for the Gevrey weight. Let
$$
M=\max\{|\xi-\eta|,|\eta|\}, \qquad m=\min\{|\xi-\eta|,|\eta|\}.
$$
Since
$$
|\xi|\leq M+m
$$
and $0<\gamma<1$, we have
$$
|\xi|^\gamma \leq M^\gamma \left(1+\frac{m}{M}\right)^\gamma.
$$
Using
$$
(1+r)^\gamma\leq 1+\gamma r^\gamma,
\qquad 0\leq r\leq1,
$$
we obtain
$$
|\xi|^\gamma \leq M^\gamma+\gamma m^\gamma.
$$
Consequently,
\begin{equation}\label{gevrey:refined}
e^{a|\xi|^\gamma} \leq e^{aM^\gamma}e^{a\gamma m^\gamma}.
\end{equation}
Moreover, \eqref{eq:lemma21} gives
$$
1+|\xi|^{\rho+1} \leq 2^{\rho+1} \left(1+\max\{|\xi-\eta|^{\rho+1},|\eta|
^{\rho+1}\}\right).
$$
We now split the integration domain into
$$
\Omega_1=\{ (\xi,\eta):|\eta|\leq|\xi-\eta|\}
$$
and
$$
\Omega_2=\{(\xi,\eta):|\xi-\eta|\leq|\eta|\}.
$$
On $\Omega_1$, estimate \eqref{gevrey:refined} gives
$$
e^{a|\xi|^\gamma} \leq e^{a|\xi-\eta|^\gamma} e^{a\gamma|\eta|^\gamma},
$$
whereas on $\Omega_2$,
$$
e^{a|\xi|^\gamma} \leq e^{a\gamma|\xi-\eta|^\gamma} e^{a|\eta|^\gamma}.
$$
Hence
\begin{align*}
\|u\otimes v\|_{\mathcal{X}_{a,\gamma}^{0,\rho+1}}
&\leq 2^{\rho+1}
\int_{\mathbb{R}^{3}} \int_{\Omega_1} (1+|\xi-\eta|^{\rho+1}) e^{a|\xi-\eta|
^\gamma}|\widehat {u}(\xi-\eta)|e^{a\gamma|\eta|^\gamma} |\widehat {v}(\eta)|
\,d\eta\,d\xi\\
&\quad+2^{\rho+1}
\int_{\mathbb{R}^{3}}\int_{\Omega_2} e^{a\gamma|\xi-\eta|^\gamma}|\widehat {u}
(\xi-\eta)|(1+|\eta|^{\rho+1})e^{a|\eta|^\gamma} |\widehat {v}(\eta)|
\,d\eta\,d\xi.
\end{align*}

By Young's convolution inequality, we obtain
\begin{align*}
\|u\otimes v\|_{\mathcal{X}_{a,\gamma}^{0,\rho+1}}
\leq 2^{\rho+1}
\Big(\|u\|_{\mathcal{X}_{a,\gamma}^{0,\rho+1}} \|v\|_{\mathcal{X}_{a\gamma,
\gamma}^{0,\rho+1}}+\|u\|_{\mathcal{X}_{a\gamma,\gamma}^{0,\rho+1}}\|v\|
_{\mathcal{X}_{a,\gamma}^{0,\rho+1}}\Big),
\end{align*}
which proves \eqref{lem2:eq1}.

Finally, we apply the interpolation estimate from the proof of 
Lemma~\ref{lem:product1},
$$
\|f\|_{\mathcal{X}_{a,\gamma}^{0,\rho+1}} \leq 2\|f\|_{\mathcal{X}_{a,\gamma}
^{-1,\rho}}^{1/2}\|\Delta f\|_{\mathcal{X}_{a,\gamma}^{-1,\rho}}^{1/2},
$$
to the factors with parameter $a$ in \eqref{lem2:eq1} to obtain
\eqref{lem2:eq2}. This completes the proof.
\end{proof}
\begin{lem}\label{lem:product3} 
Let $a'>0$, $\gamma\in(0,1)$, and $\rho\geq-1$. Let $u$ be a divergence-free 
vector field such that the quantities below are finite. Then
\begin{equation*}
\|u\cdot\nabla u\|_{\mathcal{X}_{a',\gamma}^{0,\rho+1}}
\leq
2^{\rho+4}
\|u\|_{\mathcal{X}_{a',\gamma}^{0,\rho+1}}^{3/2}
\|\Delta u\|_{\mathcal{X}_{a',\gamma}^{0,\rho+1}}^{1/2}.
\end{equation*}
\end{lem}
\begin{proof}
Since $\operatorname{div}u=0$, we have
$$
u\cdot\nabla u=\operatorname{div}(u\otimes u).
$$
Consequently,
\begin{align*}
\|u\cdot\nabla u\|_{\mathcal{X}_{a',\gamma}^{0,\rho+1}}
&\leq
\|u\otimes u\|_{\mathcal{X}_{a',\gamma}^{1,\rho+2}}\\
&\leq
\int_{\mathbb{R}^3}
\bigl(|\xi|+|\xi|^{\rho+2}\bigr)
e^{a'|\xi|^\gamma}
\int_{\mathbb{R}^3}
|\widehat u(\xi-\eta)|
|\widehat u(\eta)|\,d\eta\,d\xi.
\end{align*}
Since $0<\gamma<1$, we have
$$
e^{a'|\xi|^\gamma}
\leq
e^{a'|\xi-\eta|^\gamma}
e^{a'|\eta|^\gamma}.
$$
Moreover, for every $\xi,\eta\in\mathbb{R}^3$,
\begin{align*}
|\xi|+|\xi|^{\rho+2}
&\leq
2M+2^{\rho+2}M^{\rho+2}\\
&\leq
2^{\rho+2}
\bigl(M+M^{\rho+2}\bigr),
\end{align*}
where
$$
M=\max\{|\xi-\eta|,|\eta|\}.
$$
Splitting the integration domain into
$$
\Omega_1=\{(\xi,\eta):|\eta|\leq|\xi-\eta|\}
$$
and
$$
\Omega_2=\{(\xi,\eta):|\xi-\eta|<|\eta|\},
$$
we obtain
\begin{align*}
&\|u\cdot\nabla u\|_{\mathcal{X}_{a',\gamma}^{0,\rho+1}}\\
&\leq
2^{\rho+2}
\iint_{\Omega_1}
\bigl(|\xi-\eta|+|\xi-\eta|^{\rho+2}\bigr)
e^{a'|\xi-\eta|^\gamma}
|\widehat u(\xi-\eta)|
e^{a'|\eta|^\gamma}
|\widehat u(\eta)|\,d\eta\,d\xi\\
&\quad+
2^{\rho+2}
\iint_{\Omega_2}
e^{a'|\xi-\eta|^\gamma}
|\widehat u(\xi-\eta)|
\bigl(|\eta|+|\eta|^{\rho+2}\bigr)
e^{a'|\eta|^\gamma}
|\widehat u(\eta)|\,d\eta\,d\xi.
\end{align*}
Set
$$
U(\xi)=
\bigl(|\xi|+|\xi|^{\rho+2}\bigr)
e^{a'|\xi|^\gamma}|\widehat u(\xi)|
$$
and
$$
V(\xi)=e^{a'|\xi|^\gamma}|\widehat u(\xi)|.
$$
By Young's convolution inequality,
\begin{align*}
\|u\cdot\nabla u\|_{\mathcal{X}_{a',\gamma}^{0,\rho+1}}
&\leq
2^{\rho+2}
\left(
\|U*V\|_{L^1}
+
\|V*U\|_{L^1}
\right)\\
&\leq
2^{\rho+3}
\|U\|_{L^1}\|V\|_{L^1}\\
&=
2^{\rho+3}
\|u\|_{\mathcal{X}_{a',\gamma}^{1,\rho+2}}
\|u\|_{\mathcal{X}_{a',\gamma}^{0}}\\
&\leq
2^{\rho+3}
\|u\|_{\mathcal{X}_{a',\gamma}^{1,\rho+2}}
\|u\|_{\mathcal{X}_{a',\gamma}^{0,\rho+1}}.
\end{align*}

On the other hand, by the Cauchy--Schwarz inequality,
$$
\|f\|_{\mathcal{X}_{a',\gamma}^{1}}
\leq
\|f\|_{\mathcal{X}_{a',\gamma}^{0}}^{1/2}
\|\Delta f\|_{\mathcal{X}_{a',\gamma}^{0}}^{1/2},
$$
and
$$
\|f\|_{\mathcal{X}_{a',\gamma}^{\rho+2}}
\leq
\|f\|_{\mathcal{X}_{a',\gamma}^{\rho+1}}^{1/2}
\|\Delta f\|_{\mathcal{X}_{a',\gamma}^{\rho+1}}^{1/2}.
$$
Therefore,
\begin{align*}
\|f\|_{\mathcal{X}_{a',\gamma}^{1,\rho+2}} &= \|f\|_{\mathcal{X}_{a',\gamma}^{1}}+\|f\|_{\mathcal{X}_{a',\gamma}^{\rho+2}}\\
&\leq \|f\|_{\mathcal{X}_{a',\gamma}^{0}}^{1/2}
\|\Delta f\|_{\mathcal{X}_{a',\gamma}^{0}}^{1/2}+\|f\|_{\mathcal{X}_{a',\gamma}^{\rho+1}}^{1/2}
\|\Delta f\|_{\mathcal{X}_{a',\gamma}^{\rho+1}}^{1/2}\\
&\leq 	2\|f\|_{\mathcal{X}_{a',\gamma}^{0,\rho+1}}^{1/2}
\|\Delta f\|_{\mathcal{X}_{a',\gamma}^{0,\rho+1}}^{1/2}.
\end{align*}
Applying this estimate with $f=u$, we deduce
\begin{align*}
\|u\cdot\nabla u\|_{\mathcal{X}_{a',\gamma}^{0,\rho+1}}
&\leq
2^{\rho+4}
\|u\|_{\mathcal{X}_{a',\gamma}^{0,\rho+1}}^{3/2}
\|\Delta u\|_{\mathcal{X}_{a',\gamma}^{0,\rho+1}}^{1/2}.
\end{align*}
This completes the proof.
\end{proof}
\begin{lem}\label{lem:embedding}
Let $0<a_1<a_2$, $\gamma\in(0,1)$, and $\rho\geq-1$. Then, for every
$f\in\mathcal{X}_{a_2,\gamma}^{-1,\rho}(\mathbb{R}^3)$,
we have
\begin{equation*} 
\|f\|_{\mathcal{X}_{a_1,\gamma}^{0,\rho+1}}
\leq
C_{a_1,a_2,\gamma}
\|f\|_{\mathcal{X}_{a_2,\gamma}^{-1,\rho}},
\end{equation*}
where
$$
C_{a_1,a_2,\gamma}
:=
\sup_{r\geq0}
r e^{-(a_2-a_1)r^\gamma}
=
\left(\frac{1}{e\gamma(a_2-a_1)}\right)^{\frac{1}{\gamma}}
<\infty.
$$
\end{lem}

\begin{proof}
Since
$$
1+r^{\rho+1}=r(r^{-1}+r^\rho),
$$
we have
\begin{align*}
\|f\|_{\mathcal{X}_{a_1,\gamma}^{0,\rho+1}}
&=
\int_{\mathbb{R}^3}
(1+|\xi|^{\rho+1})
e^{a_1|\xi|^\gamma}
|\widehat f(\xi)|\,d\xi\\
&=
\int_{\mathbb{R}^3}
|\xi|e^{-(a_2-a_1)|\xi|^\gamma}
\left(|\xi|^{-1}+|\xi|^\rho\right)
e^{a_2|\xi|^\gamma}
|\widehat f(\xi)|\,d\xi\\
&\leq
C_{a_1,a_2,\gamma}
\|f\|_{\mathcal{X}_{a_2,\gamma}^{-1,\rho}}.
\end{align*}
This completes the proof.
\end{proof}
\begin{rem}
For $\gamma\in(0,1)$, taking $a_1=a\gamma$ and $a_2=a$ in Lemma 
\ref{lem:embedding}, we obtain
\begin{equation}\label{proofi:eq3}
\|f\|_{\mathcal{X}_{a\gamma,\gamma}^{0,\rho+1}}
\leq M_0\,\|f\|_{\mathcal{X}_{a,\gamma}^{-1,\rho}},
\end{equation}
where
$$
M_0=M_0(a,\gamma)
:=\sup_{r\geq0} r\,e^{-a(1-\gamma)r^\gamma}
=\bigl(e\,a\gamma(1-\gamma)\bigr)^{-1/\gamma}.
$$
\end{rem}
\begin{lem}\label{lem:nonhom-interpolation}
Let $\rho\geq-1$ and $s>1$. Then, for every $u$ such that the
quantities below are finite, we have
\begin{equation}\label{lem:nonhom-interpolation:eq1}
\|u\|_{\mathcal{X}^{0,\rho+1}}
\leq
2^{1-\frac1s}
\|u\|_{\mathcal{X}^{-1,\rho}}^{1-\frac1s}
\left(
\|u\|_{\mathcal{X}^{s-1}}
+
\|u\|_{\mathcal{X}^{s+\rho}}
\right)^{\frac1s}.
\end{equation}
Consequently,
\begin{equation}\label{lem:nonhom-interpolation:eq2}
\|u\|_{\mathcal{X}^{s-1}}
+
\|u\|_{\mathcal{X}^{s+\rho}}
\geq
2^{1-s}
\frac{
\|u\|_{\mathcal{X}^{0,\rho+1}}^{s}
}{
\|u\|_{\mathcal{X}^{-1,\rho}}^{s-1}
}.
\end{equation}
\end{lem}
\begin{proof}
Since
$$
0=
\left(1-\frac1s\right)(-1)
+\frac1s(s-1),
$$
the interpolation inequality gives
$$
\|u\|_{\mathcal{X}^{0}}
\leq
\|u\|_{\mathcal{X}^{-1}}^{1-\frac1s}
\|u\|_{\mathcal{X}^{s-1}}^{\frac1s}.
$$
Similarly, since
$$
\rho+1=
\left(1-\frac1s\right)\rho
+\frac1s(s+\rho),
$$
we have
$$
\|u\|_{\mathcal{X}^{\rho+1}}
\leq
\|u\|_{\mathcal{X}^{\rho}}^{1-\frac1s}
\|u\|_{\mathcal{X}^{s+\rho}}^{\frac1s}.
$$
Therefore,
\begin{align*}
\|u\|_{\mathcal{X}^{0,\rho+1}}
&=
\|u\|_{\mathcal{X}^{0}}
+
\|u\|_{\mathcal{X}^{\rho+1}}\\
&\leq
\|u\|_{\mathcal{X}^{-1,\rho}}^{1-\frac1s}
\left(
\|u\|_{\mathcal{X}^{s-1}}^{\frac1s}
+
\|u\|_{\mathcal{X}^{s+\rho}}^{\frac1s}
\right).
\end{align*}
Since $s>1$, the function $x\mapsto x^{1/s}$ is concave, and hence
$$
x^{\frac{1}{s}}+y^{\frac{1}{s}}
\leq
2^{1-\frac1s}(x+y)^{\frac{1}{s}},
\qquad x,y\geq0.
$$
Thus,
$$
\|u\|_{\mathcal{X}^{0,\rho+1}}
\leq
2^{1-\frac1s}
\|u\|_{\mathcal{X}^{-1,\rho}}^{1-\frac1s}
\left(
\|u\|_{\mathcal{X}^{s-1}}
+
\|u\|_{\mathcal{X}^{s+\rho}}
\right)^{\frac1s},
$$
which proves \eqref{lem:nonhom-interpolation:eq1}.

Raising both sides to the power $s$ and rearranging, we obtain
\eqref{lem:nonhom-interpolation:eq2}.
\end{proof}
The following interpolation inequality will be useful in the proof of the 
exponential lower bound; see \cite{SB20}.
\begin{lem}\label{lem:L2-X0}
Let $s\geq\frac{3}{2}$. Then, for every $u\in L^2(\mathbb{R}^3)\cap\mathcal{X}
^s(\mathbb{R}^3)$, we have
\begin{equation*}
\|u\|_{\mathcal{X}^{0}}
\leq
C_s
\|u\|_{L^2}^{\frac{s}{s+\frac{3}{2}}}
\|u\|_{\mathcal{X}^{s}}^{
\frac{\frac{3}{2}}{s+\frac{3}{2}}},
\end{equation*}
where
$$
C_s=
\left(1+\frac{3}{2s}\right)
\left(\frac{2s}{3}\right)^{\frac{3}{2s+3}}
\left(\frac{4\pi}{3}\right)^{\frac{s}{2s+3}}.
$$
\end{lem}
\begin{proof}
Let $R>0$. We split the Fourier integral as
\begin{align*}
\|u\|_{\mathcal{X}^{0}}
&=
\int_{|\xi|<R}|\widehat u(\xi)|\,d\xi
+
\int_{|\xi|>R}|\widehat u(\xi)|\,d\xi.
\end{align*}
By the Cauchy--Schwarz inequality and Plancherel's theorem,
\begin{align*}
\int_{|\xi|<R}|\widehat u(\xi)|\,d\xi
&\leq
\left(\frac{4\pi R^3}{3}\right)^{1/2}
\|\widehat u\|_{L^2}\\
&=
\left(\frac{4\pi}{3}\right)^{1/2}
R^{3/2}\|u\|_{L^2}.
\end{align*}
On the other hand,
\begin{align*}
\int_{|\xi|>R}|\widehat u(\xi)|\,d\xi
&\leq
R^{-s}
\int_{|\xi|>R}
|\xi|^s|\widehat u(\xi)|\,d\xi\\
&\leq
R^{-s}\|u\|_{\mathcal{X}^{s}}.
\end{align*}
Consequently,
\begin{equation}\label{lem:L2-X0:aux}
\|u\|_{\mathcal{X}^{0}}
\leq
\left(\frac{4\pi}{3}\right)^{1/2}
R^{3/2}\|u\|_{L^2}
+
R^{-s}\|u\|_{\mathcal{X}^{s}}.
\end{equation}
The result is trivial for $u=0$. Hence, we assume that $u\neq0$ and set
$$
A=\left(\frac{4\pi}{3}\right)^{1/2}\|u\|_{L^2},
\qquad
B=\|u\|_{\mathcal{X}^{s}}.
$$
Consider the function
$$
\varphi(R)=AR^{3/2}+BR^{-s},\qquad R>0.
$$
This function attains its minimum at
$$
R_0=\left(\frac{2sB}{3A}\right)^{
\frac{1}{s+\frac32}}.
$$
Substituting this value into \eqref{lem:L2-X0:aux}, we obtain
\begin{align*}
\|u\|_{\mathcal{X}^{0}}
&\leq
\left(1+\frac{3}{2s}\right)
\left(\frac{2s}{3}\right)^{\frac{3}{2s+3}}
A^{\frac{s}{s+\frac32}}
B^{\frac{\frac32}{s+\frac32}}\\
&=
C_s
\|u\|_{L^2}^{\frac{s}{s+\frac32}}
\|u\|_{\mathcal{X}^{s}}^{
\frac{\frac32}{s+\frac32}}.
\end{align*}
This completes the proof.
\end{proof}
We now establish a corresponding estimate for the second component of the 
nonhomogeneous norm.

\begin{lem}\label{lem:L2-rho}
Let $\rho\geq-1$ and $s>\rho+1$. For every $u\in L^2(\mathbb R^3)\cap\mathcal 
X^s(\mathbb R^3)$, we have
\begin{equation*} 
\|u\|_{\mathcal X^{\rho+1}}
\leq C_{\rho,s}
\|u\|_{L^2}^{\frac{s-\rho-1}{s+\frac32}}
\|u\|_{\mathcal X^s}^{\frac{\rho+\frac52}{s+\frac32}},
\end{equation*}
where
$$
C_{\rho,s}=
\left(1+\frac{\rho+\frac52}{s-\rho-1}\right)
\left(\frac{s-\rho-1}{\rho+\frac52}\right)^{
\frac{\rho+\frac52}{s+\frac32}}
\left(\frac{4\pi}{2\rho+5}\right)^{
\frac{s-\rho-1}{2s+3}}.
$$
\end{lem}
\begin{proof}
Let $R>0$. Splitting the Fourier integral into low and high frequencies, we have
\begin{align*}
\|u\|_{\mathcal X^{\rho+1}}
={}&
\int_{|\xi|<R}|\xi|^{\rho+1}|\widehat u(\xi)|\,d\xi\\
&+
\int_{|\xi|>R}|\xi|^{\rho+1}|\widehat u(\xi)|\,d\xi.
\end{align*}
By the Cauchy--Schwarz inequality and Plancherel's theorem (with the unitary 
Fourier transform),
\begin{align*}
\int_{|\xi|<R}|\xi|^{\rho+1}|\widehat u(\xi)|\,d\xi
&\leq
\left(\int_{|\xi|<R}|\xi|^{2\rho+2}\,d\xi\right)^{1/2}
\|u\|_{L^2}\\
&=
\left(\frac{4\pi}{2\rho+5}\right)^{1/2}
R^{\rho+\frac52}\|u\|_{L^2}.
\end{align*}
Since $s>\rho+1$, we also have
\begin{align*}
\int_{|\xi|>R}|\xi|^{\rho+1}|\widehat u(\xi)|\,d\xi
&\leq
R^{\rho+1-s}
\int_{|\xi|>R}|\xi|^s|\widehat u(\xi)|\,d\xi\\
&\leq
R^{\rho+1-s}\|u\|_{\mathcal X^s}.
\end{align*}
Thus,
\begin{equation}\label{lem:L2-rho:split}
\|u\|_{\mathcal X^{\rho+1}}
\leq
C_\rho R^{\rho+\frac52}\|u\|_{L^2}
+
R^{\rho+1-s}\|u\|_{\mathcal X^s},
\qquad
C_\rho=\left(\frac{4\pi}{2\rho+5}\right)^{1/2}.
\end{equation}
The result is trivial for $u=0$. Hence, we assume that $u\neq0$ and set
$$
A=C_\rho\|u\|_{L^2},
\qquad
B=\|u\|_{\mathcal X^s},
\qquad
\alpha=\rho+\frac52,
\qquad
\beta=s-\rho-1.
$$
Both $\alpha$ and $\beta$ are positive. Consider
$$
\varphi(R)=AR^\alpha+B R^{-\beta},
\qquad R>0.
$$
Its derivative is
$$
\varphi'(R)
=
\alpha AR^{\alpha-1}
-
\beta BR^{-\beta-1}.
$$
Hence, the unique critical point is
$$
R_0=
\left(\frac{\beta B}{\alpha A}\right)^{
\frac{1}{\alpha+\beta}}
=
\left(
\frac{(s-\rho-1)B}{(\rho+\frac52)A}
\right)^{\frac{1}{s+\frac32}}.
$$
Since $\varphi(R)\to+\infty$ both as $R\to0^+$ and as $R\to+\infty$,
the function attains its global minimum at $R_0$.

At this point,
$$
BR_0^{-\beta}
=
\frac{\alpha}{\beta}AR_0^\alpha.
$$
Therefore,
\begin{align*}
\varphi(R_0)
&=
\left(1+\frac{\alpha}{\beta}\right)
AR_0^\alpha\\
&=
\left(1+\frac{\alpha}{\beta}\right)
\left(\frac{\beta}{\alpha}\right)^{
\frac{\alpha}{\alpha+\beta}}
A^{\frac{\beta}{\alpha+\beta}}
B^{\frac{\alpha}{\alpha+\beta}}.
\end{align*}
 
Substituting the definitions of $A$, $B$, $\alpha$, and $\beta$ into
\eqref{lem:L2-rho:split}, we obtain the desired inequality with the stated
constant $C_{\rho,s}$.

This completes the proof.
\end{proof} 
\section{Proof of Theorem \eqref{Bound}} 
\subsection{Proof of Theorem~\ref{Bound} (i)}
Let $u\in \mathcal{C}\bigl([0,T^{*}),\mathcal{X}_{a,\gamma}^{-1,\rho}(\mathbb{R}
^{3})\bigr)$ be the maximal solution of the system \eqref{NS}, and assume that 
$T^{*}<\infty$. We prove the first assertion by contradiction.

Suppose that
$$
\limsup_{t\nearrow T^{*}}\|u(t)\|_{\mathcal{X}_{a,\gamma}^{-1,\rho}} <\infty.
$$
Then there exists $M>0$ such that
\begin{equation}\label{proofi:eq1}
\|u(t)\|_{\mathcal{X}_{a,\gamma}^{-1,\rho}} \leq M, \qquad 0\leq t<T^{*}.
\end{equation}

We first establish an integrability estimate for the dissipative term. Applying the 
Fourier transform to the system \eqref{NS}, using the usual regularization 
argument, and multiplying by
$$
\left(|\xi|^{-1}+|\xi|^{\rho}\right)e^{a|\xi|^\gamma},
$$
we obtain
\begin{equation}\label{proofi:eq2}
\|u(t)\|_{\mathcal{X}_{a,\gamma}^{-1,\rho}} + \mu\int_{0}^{t}\|\Delta u(\tau)\|_{\mathcal{X}
_{a,\gamma}^{-1,\rho}}\,d\tau
\leq\|u^{0}\|_{\mathcal{X}_{a,\gamma}^{-1,\rho}}+\int_{0}^{t}\|u\cdot\nabla u\|_{\mathcal{X}
_{a,\gamma}^{-1,\rho}}\,d\tau.
\end{equation}
By Lemma~\ref{lem:product2} with $v=u$, we have
\begin{equation}\label{proofi:eq4}
\|u\cdot\nabla u\|_{\mathcal{X}_{a,\gamma}^{-1,\rho}}
\leq 2^{\rho+3}
\|u\|_{\mathcal{X}_{a,\gamma}^{-1,\rho}}^{1/2}
\|\Delta u\|_{\mathcal{X}_{a,\gamma}^{-1,\rho}}^{1/2}
\|u\|_{\mathcal{X}_{a\gamma,\gamma}^{0,\rho+1}}.
\end{equation}
Applying the embedding~\eqref{proofi:eq3} to the last factor in
\eqref{proofi:eq4} and then using~\eqref{proofi:eq1}, we obtain
$$
\begin{aligned}
\|u\cdot\nabla u\|_{\mathcal{X}_{a,\gamma}^{-1,\rho}}
&\leq 2^{\rho+3}M_0
\|u\|_{\mathcal{X}_{a,\gamma}^{-1,\rho}}^{3/2}
\|\Delta u\|_{\mathcal{X}_{a,\gamma}^{-1,\rho}}^{1/2}\\
&\leq 2^{\rho+3}M_0M^{3/2}
\|\Delta u\|_{\mathcal{X}_{a,\gamma}^{-1,\rho}}^{1/2}.
\end{aligned}
$$
By Young's inequality,
$$
2^{\rho+3}M_{0}M^{3/2} \|\Delta u\|_{\mathcal{X}_{a,\gamma}^{-1,\rho}}^{1/2}
\leq \frac{\mu}{2} \|\Delta u\|_{\mathcal{X}_{a,\gamma}^{-1,\rho}}+
C_{\mu,\rho}M_{0}^{2}M^{3},
$$
where $C_{\mu,\rho}=\frac{2^{2\rho+5}}{\mu }$. Substituting this estimate into 
\eqref{proofi:eq2} gives
\begin{align*}
\|u(t)\|_{\mathcal{X}_{a,\gamma}^{-1,\rho}} + \frac{\mu}{2}\int_{0}^{t}\|\Delta 
u(\tau)\|_{\mathcal{X}_{a,\gamma}^{-1,\rho}}
\,d\tau\leq \|u^{0}\|_{\mathcal{X}_{a,\gamma}^{-1,\rho}} +C_{\mu,\rho}M_{0}^{2}M^{3}t.
\end{align*}
Since $T^{*}<\infty$, we infer that
\begin{equation}\label{proofi:eq6}
\int_{0}^{T^{*}}\|\Delta u(\tau)\|_{\mathcal{X}_{a,\gamma}^{-1,\rho}}
\,d\tau<\infty.
\end{equation}
Moreover, Lemma~\ref{lem:product1} with $u=v$ and \eqref{proofi:eq1} imply
$$
\|u\cdot\nabla u\|_{\mathcal{X}_{a,\gamma}^{-1,\rho}} \leq 2^{\rho+4}M\|\Delta u\|
_{\mathcal{X}_{a,\gamma}^{-1,\rho}}.
$$
Therefore, by \eqref{proofi:eq6},
\begin{equation}\label{proofi:eq7}
\int_{0}^{T^{*}}\|u\cdot\nabla u\|_{\mathcal{X}_{a,\gamma}^{-1,\rho}}
\,d\tau<\infty.
\end{equation}
We now prove that $u(t)$ converges in $\mathcal{X}_{a,\gamma}^{-1,\rho}(\mathbb{R}
^{3})$ as $t\nearrow T^{*}$. Let $(t_n)_{n\in\mathbb{N}}$ be an arbitrary strictly  
increasing sequence in $(0,T^{*})$ such that $t_n\nearrow T^{*}$. For 
$t\in[0,T^{*})$, Duhamel's formula gives
$$
u(t)=e^{\mu t\Delta}u^{0}
-\int_{0}^{t}e^{\mu(t-\tau)\Delta}
\mathbb{P}(u\cdot\nabla u)(\tau)\,d\tau.
$$
Thus, for $n<m$, splitting the integral at $t_n$ yields
\begin{align*}
u(t_m)-u(t_n)
&=
\underbrace{\bigl(e^{\mu t_m\Delta}-e^{\mu t_n\Delta}\bigr)u^{0}}
_{I_{n,m}}\\
&\quad-
\underbrace{\int_{0}^{t_n}
\bigl(e^{\mu(t_m-\tau)\Delta}-e^{\mu(t_n-\tau)\Delta}\bigr)
\mathbb{P}(u\cdot\nabla u)(\tau)\,d\tau}_{J_{n,m}}\\
&\quad-
\underbrace{\int_{t_n}^{t_m}e^{\mu(t_m-\tau)\Delta}
\mathbb{P}(u\cdot\nabla u)(\tau)\,d\tau}_{K_{n,m}}.
\end{align*}
We estimate the three terms separately. For $I_{n,m}$, the Fourier
representation of the heat semigroup gives
\begin{align*}
\|I_{n,m}\|_{\mathcal{X}_{a,\gamma}^{-1,\rho}}
&=
\int_{\mathbb{R}^{3}}
\bigl(|\xi|^{-1}+|\xi|^{\rho}\bigr)e^{a|\xi|^{\gamma}}
e^{-\mu t_n|\xi|^{2}}
\bigl(1-e^{-\mu(t_m-t_n)|\xi|^{2}}\bigr)
|\widehat{u^{0}}(\xi)|\,d\xi\\
&\leq
\int_{\mathbb{R}^{3}}
\bigl(|\xi|^{-1}+|\xi|^{\rho}\bigr)e^{a|\xi|^{\gamma}}
\bigl(1-e^{-\mu(T^{*}-t_n)|\xi|^{2}}\bigr)
|\widehat{u^{0}}(\xi)|\,d\xi,
\end{align*}
where we used $e^{-\mu t_n|\xi|^{2}}\leq1$ and $0<t_m-t_n\leq T^{*}-t_n$.

As $n\to\infty$, the factor $1-e^{-\mu(T^{*}-t_n)|\xi|^{2}}$ tends to zero for 
every $\xi$ and lies between $0$ and $1$. Since $u^{0}\in\mathcal{X}_{a,\gamma}
^{-1,\rho}$, the dominated convergence theorem yields
\begin{equation}\label{proofi:I}
\lim_{n\to\infty}\sup_{m>n}
\|I_{n,m}\|_{\mathcal{X}_{a,\gamma}^{-1,\rho}}=0.
\end{equation}
Next, we estimate $J_{n,m}$. Since the Fourier symbol of the Leray
projector $\mathbb P$ is uniformly bounded, there exists a universal
constant $C>0$ such that
$$
|\widehat{\mathbb P f}(\xi)|\leq C|\widehat f(\xi)|
$$
for almost every $\xi\in\mathbb R^3$. For $0\leq\tau\leq t_n$ and $m>n$, we have
\begin{align*}
\left|e^{-\mu(t_m-\tau)|\xi|^2}
      -e^{-\mu(t_n-\tau)|\xi|^2}\right|
&=e^{-\mu(t_n-\tau)|\xi|^2}
  \bigl(1-e^{-\mu(t_m-t_n)|\xi|^2}\bigr)\\
&\leq 1-e^{-\mu(T^*-t_n)|\xi|^2}.
\end{align*}
Consequently, extending the time integral to $(0,T^*)$ gives
\begin{align*}
\|J_{n,m}\|_{\mathcal X_{a,\gamma}^{-1,\rho}}
&\leq C\int_0^{T^*}\int_{\mathbb R^3}
\bigl(|\xi|^{-1}+|\xi|^\rho\bigr)e^{a|\xi|^\gamma}
\bigl(1-e^{-\mu(T^*-t_n)|\xi|^2}\bigr)\\
&\hspace{3cm}\times
\left|\widehat{u\cdot\nabla u}(\tau,\xi)\right|\,d\xi\,d\tau.
\end{align*}
The factor $1-e^{-\mu(T^*-t_n)|\xi|^2}$ lies between $0$ and $1$ and tends to zero 
for each $\xi$ as $n\to\infty$. By \eqref{proofi:eq7}, the remaining factors are 
integrable on $(0,T^*)\times\mathbb R^3$. The dominated convergence theorem
therefore yields
\begin{equation}\label{proofi:J}
\lim_{n\to\infty}\sup_{m>n}
\|J_{n,m}\|_{\mathcal X_{a,\gamma}^{-1,\rho}}=0.
\end{equation}
Finally, by the contractivity of the heat semigroup and the boundedness of the 
Leray projector, we have
\begin{align*}
\|K_{n,m}\|_{\mathcal X_{a,\gamma}^{-1,\rho}}
&\leq C\int_{t_n}^{t_m}
\|(u\cdot\nabla u)(\tau)\|_{\mathcal X_{a,\gamma}^{-1,\rho}}
\,d\tau\\
&\leq C\int_{t_n}^{T^*}
\|(u\cdot\nabla u)(\tau)\|_{\mathcal X_{a,\gamma}^{-1,\rho}}
\,d\tau.
\end{align*}
By \eqref{proofi:eq7}, the last integral tends to zero as $t_n\nearrow T^*$. 
Consequently,
\begin{equation}\label{proofi:K}
\lim_{n\to\infty}\sup_{m>n}
\|K_{n,m}\|_{\mathcal X_{a,\gamma}^{-1,\rho}}=0.
\end{equation}
Combining \eqref{proofi:I}, \eqref{proofi:J}, and \eqref{proofi:K}, we conclude 
that
$$
\lim_{n,m\to\infty}
\|u(t_m)-u(t_n)\|_{\mathcal{X}_{a,\gamma}^{-1,\rho}}=0.
$$
Moreover, the same estimates hold for any two times $0<t<t'<T^*$ as $t,t'\nearrow 
T^*$. Consequently, by the completeness of $\mathcal{X}_{a,\gamma}^{-1,\rho}
(\mathbb{R}^3)$, there exists $u^*\in\mathcal{X}_{a,\gamma}^{-1,\rho}(\mathbb{R}
^3)$ such that
$$
\lim_{t\nearrow T^*}u(t)=u^*
\quad\text{in}\quad
\mathcal{X}_{a,\gamma}^{-1,\rho}(\mathbb{R}^3).
$$
By the local existence and uniqueness result in \cite{JL26}, the initial datum 
$u^*$ gives rise to a unique local solution $v$ on $[0,T_1]$ for some $T_1>0$, with
$$
v\in\mathcal{C}\bigl(
[0,T_1],\mathcal{X}_{a,\gamma}^{-1,\rho}(\mathbb{R}^3)
\bigr),
\qquad v(0)=u^*.
$$
We define
$$
\widetilde u(t)=
\begin{cases}
u(t), & 0\leq t<T^*,\\
v(t-T^*), & T^*\leq t\leq T^*+T_1.
\end{cases}
$$
Since $u(t)\to u^*=v(0)$ in
$\mathcal{X}_{a,\gamma}^{-1,\rho}(\mathbb{R}^3)$ as $t\nearrow T^*$,
the two pieces join continuously at $T^*$.

The integrability of the nonlinear term in \eqref{proofi:eq7}
allows us to pass to the limit as $t\nearrow T^*$ in Duhamel's formula for $u$.
For $t\geq T^*$, substituting the resulting expression for $u^*$ into
Duhamel's formula for $v(t-T^*)$ and using the semigroup property
yields Duhamel's formula for $\widetilde u$ with initial datum $u(0)$.
Thus $\widetilde u$ extends $u$ beyond $T^*$, contradicting the
maximality of $T^*$.

Consequently,
$$
\limsup_{t\nearrow T^*}
\|u(t)\|_{\mathcal{X}_{a,\gamma}^{-1,\rho}}
=+\infty.
$$
This proves assertion \emph{(i)}. 
\subsection{Proof of Theorem~\ref{Bound} (ii)}
We now prove that
\begin{equation*}
\int_{0}^{T^{*}}\|u(\tau)\|_{\mathcal{X}_{a\gamma,\gamma}^{0,\rho+1}}^{2}\,d\tau=+
\infty.
\end{equation*}
From the Fourier energy estimate obtained in the proof of assertion \emph{(i)}, we 
have, for every $t\in[0,T^{*})$,
\begin{align}
\|u(t)\|_{\mathcal{X}_{a,\gamma}^{-1,\rho}}+ \mu\int_{0}^{t}\|\Delta u(\tau)\|
_{\mathcal{X}_{a,\gamma}^{-1,\rho}}\,d\tau \leq \|u^{0}\|_{\mathcal{X}_{a,\gamma}
^{-1,\rho}}+\int_{0}^{t}\|u\cdot\nabla u\|_{\mathcal{X}_{a,\gamma}^{-1,\rho}}
\,d\tau.\label{proofii:eq1}
\end{align}
Applying Lemma~\ref{lem:product2} with $v=u$, we obtain
\begin{align*}
\|u\cdot\nabla u\|_{\mathcal{X}_{a,\gamma}^{-1,\rho}}\leq 2^{\rho+3}\|u\|
_{\mathcal{X}_{a,\gamma}^{-1,\rho}}^{1/2}\|\Delta u\|_{\mathcal{X}_{a,\gamma}
^{-1,\rho}}^{1/2}\|u\|_{\mathcal{X}_{a\gamma,\gamma}^{0,\rho+1}}.
\end{align*}
By Young's inequality,
\begin{equation*} 
2^{\rho+3}\|u\|_{\mathcal{X}_{a,\gamma}^{-1,\rho}}^{1/2}\|\Delta u\|
_{\mathcal{X}_{a,\gamma}^{-1,\rho}}^{1/2}\|u\|_{\mathcal{X}_{a\gamma,\gamma}
^{0,\rho+1}}\leq\frac{\mu}{2}\|\Delta u\|_{\mathcal{X}_{a,\gamma}^{-1,\rho}}
+C_{\mu,\rho}\|u\|_{\mathcal{X}_{a,\gamma}^{-1,\rho}}\|u\|_{\mathcal{X}_{a\gamma,
\gamma}^{0,\rho+1}}^{2},
\end{equation*}
where one may take
$$
C_{\mu,\rho}=\frac{2^{2\rho+5}}{\mu}.
$$
Substituting this estimate into \eqref{proofii:eq1}, we obtain
\begin{align*}
\|u(t)\|_{\mathcal{X}_{a,\gamma}^{-1,\rho}}+\frac{\mu}{2}\int_{0}^{t}\|\Delta u(\tau)\|
_{\mathcal{X}_{a,\gamma}^{-1,\rho}}\,d\tau
\leq &\|u^{0}\|_{\mathcal{X}_{a,\gamma}^{-1,\rho}}+C_{\mu,\rho}\int_{0}^{t}\|u(\tau)\|
_{\mathcal{X}_{a,\gamma}^{-1,\rho}}\|u(\tau)\|_{\mathcal{X}_{a\gamma,\gamma}^{0,\rho+1}}^{2}
\,d\tau.\label{proofii:eq3}
\end{align*}
Dropping the nonnegative dissipative term and applying Gronwall's inequality, we 
get
\begin{equation}\label{proofii:eq4}
\|u(t)\|_{\mathcal{X}_{a,\gamma}^{-1,\rho}}
\leq\|u^{0}\|_{\mathcal{X}_{a,\gamma}^{-1,\rho}}\exp\left(C_{\mu,\rho}\int_{0}^{t}\|u(\tau)\|
_{\mathcal{X}_{a\gamma,\gamma}^{0,\rho+1}}^{2}\,d\tau\right).
\end{equation}
Suppose for contradiction that
$$
\int_{0}^{T^{*}}\|u(\tau)\|_{\mathcal{X}_{a\gamma,\gamma}^{0,\rho+1}}^{2}\,d\tau<\infty.
$$
Then \eqref{proofii:eq4} implies
$$
\sup_{0\leq t<T^{*}}\|u(t)\|_{\mathcal{X}_{a,\gamma}^{-1,\rho}}<\infty.
$$
This contradicts assertion \emph{(i)}, namely
$$
\limsup_{t\nearrow T^{*}}\|u(t)\|_{\mathcal{X}_{a,\gamma}^{-1,\rho}}=+\infty.
$$
Therefore,
$$
\int_{0}^{T^{*}}\|u(\tau)\|_{\mathcal{X}_{a\gamma,\gamma}^{0,\rho+1}}^{2}\,d\tau =+\infty.
$$
This completes the proof of assertion \emph{(ii)}.
\subsection{Proof of Theorem~\ref{Bound} (iii)}

We divide the proof into two steps. First, we establish a lower bound in the 
intermediate nonhomogeneous Lei--Lin--Gevrey space $\mathcal{X}_{a\gamma,\gamma}
^{0,\rho+1}$. Then, by decreasing the Gevrey radius and comparing the corresponding 
maximal existence times, we derive the desired lower bound in the non-Gevrey space 
$\mathcal{X}^{0,\rho+1}$.

\medskip

\subsubsection{Step 1. Lower bound in $\mathcal{X}_{a\gamma,\gamma}^{0,\rho+1}$.}

From assertion \emph{(ii)}, we have
$$
\int_0^{T^*}\|u(z)\|_{\mathcal{X}_{a\gamma,\gamma}^{0,\rho+1}}^2\,dz=+\infty.
$$
Consequently, for every $t\in[0,T^*)$,
\begin{equation}\label{proofiii:eq1}
\int_t^{T^*}\|u(z)\|_{\mathcal{X}_{a\gamma,\gamma}^{0,\rho+1}}^2\,dz=+\infty.
\end{equation}
We now derive an estimate in
$\mathcal{X}_{a\gamma,\gamma}^{0,\rho+1}$.
For $0\leq t<T<T^*$, applying the Fourier transform to the system \eqref{NS}, 
multiplying by
$$
(1+|\xi|^{\rho+1})e^{a\gamma|\xi|^\gamma},
$$
and integrating with respect to $\xi$, we obtain
\begin{align}
&\|u(T)\|_{\mathcal{X}_{a\gamma,\gamma}^{0,\rho+1}}+\mu\int_t^T\|\Delta u(z)\|_{\mathcal{X}
_{a\gamma,\gamma}^{0,\rho+1}}\,dz\nonumber\\
&\qquad\leq\|u(t)\|_{\mathcal{X}_{a\gamma,\gamma}^{0,\rho+1}}+\int_t^T\|u\cdot\nabla u(z)\|_
{\mathcal{X}_{a\gamma,\gamma}^{0,\rho+1}}\,dz.
\label{proofiii:eq2}
\end{align}
Applying Lemma~\ref{lem:product3} with $a'=a\gamma$, we obtain
\begin{equation*}
\|u\cdot\nabla u\|_{\mathcal{X}_{a\gamma,\gamma}^{0,\rho+1}}
\leq 2^{\rho+4}
\|u\|_{\mathcal{X}_{a\gamma,\gamma}^{0,\rho+1}}^{3/2}
\|\Delta u\|_{\mathcal{X}_{a\gamma,\gamma}^{0,\rho+1}}^{1/2}.
\end{equation*}
Hence, by Young's inequality,
\begin{align}
\|u\cdot\nabla u\|_{\mathcal{X}_{a\gamma,\gamma}^{0,\rho+1}}
\leq{}& \frac{\mu}{2}\|\Delta u\|_{\mathcal{X}_{a\gamma,\gamma}^{0,\rho+1}}+
\frac{2^{2\rho+7}}{\mu}\|u\|_{\mathcal{X}_{a\gamma,\gamma}^{0,\rho+1}}^{3}.
\label{proofiii:eq4}
\end{align}
Substituting \eqref{proofiii:eq4} into \eqref{proofiii:eq2}, we obtain
\begin{align*}
&\|u(T)\|_{\mathcal{X}_{a\gamma,\gamma}^{0,\rho+1}}+\frac{\mu}{2}
\int_t^T\|\Delta u(z)\|_{\mathcal{X}_{a\gamma,\gamma}^{0,\rho+1}}\,dz\nonumber\\
&\qquad\leq \|u(t)\|_{\mathcal{X}_{a\gamma,\gamma}^{0,\rho+1}}+\frac{2^{2\rho+7}}{\mu}
\int_t^T\|u(z)\|_{\mathcal{X}_{a\gamma,\gamma}^{0,\rho+1}}^{3}\,dz.
\end{align*}
Dropping the nonnegative dissipative term, we get
\begin{align*}
\|u(T)\|_{\mathcal{X}_{a\gamma,\gamma}^{0,\rho+1}}
\leq{}&\|u(t)\|_{\mathcal{X}_{a\gamma,\gamma}^{0,\rho+1}}+\frac{2^{2\rho+7}}{\mu}
\int_t^T\|u(z)\|_{\mathcal{X}_{a\gamma,\gamma}^{0,\rho+1}}^{2}\|u(z)\|_{\mathcal{X}_{a\gamma,
\gamma}^{0,\rho+1}}\,dz.
\end{align*}
Therefore, Gronwall's inequality gives
\begin{equation}\label{proofiii:eq7}
\|u(T)\|_{\mathcal{X}_{a\gamma,\gamma}^{0,\rho+1}}
\leq\|u(t)\|_{\mathcal{X}_{a\gamma,\gamma}^{0,\rho+1}}\exp\left(\frac{2^{2\rho+7}}{\mu}
\int_t^T\|u(z)\|_{\mathcal{X}_{a\gamma,\gamma}^{0,\rho+1}}^{2}\,dz\right).
\end{equation}
Squaring \eqref{proofiii:eq7}, multiplying both sides by the reciprocal
of the resulting exponential factor, and integrating with respect to $T$
over $[t,T_1]$, where $t<T_1<T^*$, we obtain
\begin{align*}
&\int_t^{T_1}
\|u(T)\|_{\mathcal{X}_{a\gamma,\gamma}^{0,\rho+1}}^2
\exp\left(
-\frac{2^{2\rho+8}}{\mu}
\int_t^T
\|u(z)\|_{\mathcal{X}_{a\gamma,\gamma}^{0,\rho+1}}^2\,dz
\right)dT\\
&\qquad\leq
(T_1-t)\|u(t)\|_{\mathcal{X}_{a\gamma,\gamma}^{0,\rho+1}}^2\\
&\qquad\leq
(T^*-t)\|u(t)\|_{\mathcal{X}_{a\gamma,\gamma}^{0,\rho+1}}^2.
\end{align*}
By the fundamental theorem of calculus, the integral on the left equals
$$
\frac{\mu}{2^{2\rho+8}}
\left[
1-\exp\left(
-\frac{2^{2\rho+8}}{\mu}
\int_t^{T_1}
\|u(z)\|_{\mathcal{X}_{a\gamma,\gamma}^{0,\rho+1}}^2\,dz
\right)
\right].
$$
By \eqref{proofiii:eq1}, the integral in the exponent tends to
$+\infty$ as $T_1\nearrow T^*$. Therefore,
$$
\frac{\mu}{2^{2\rho+8}}
\leq
(T^*-t)\|u(t)\|_{\mathcal{X}_{a\gamma,\gamma}^{0,\rho+1}}^2.
$$
Consequently,
\begin{equation}\label{proofiii:eq12}
\|u(t)\|_{\mathcal{X}_{a\gamma,\gamma}^{0,\rho+1}}
\geq\frac{\sqrt{\mu}}{2^{\rho+4}}\frac{1}{\sqrt{T^*-t}},\qquad \forall \,0\leq t<T^*.
\end{equation}
\medskip
\subsubsection{Step 2. Lower bound in the non-Gevrey space $\mathcal{X}
^{0,\rho+1}$.}
 
For $b>0$, denote by $T_b^*$ the maximal existence time of the solution in $
\mathcal{X}_{b,\gamma}^{-1,\rho}(\mathbb{R}^3)$. In particular,
$$
T_a^*=T^*.
$$
Since $0<\gamma<1$, we have
$$
a\gamma<a\sqrt{\gamma}<a.
$$
Moreover,
$$
\mathcal{X}_{a,\gamma}^{-1,\rho}
\hookrightarrow
\mathcal{X}_{a\sqrt{\gamma},\gamma}^{-1,\rho},
$$
and therefore
\begin{equation}\label{proofiii:eq13}
T_a^*\leq T_{a\sqrt{\gamma}}^*.
\end{equation}
On the other hand, applying Lemma~\ref{lem:embedding} with
$a_1=a\gamma$ and $a_2=a\sqrt{\gamma}$,
we obtain
\begin{equation}\label{proofiii:eq14}
\|u(t)\|_{\mathcal{X}_{a\gamma,\gamma}^{0,\rho+1}}
\leq C_{a,\gamma}
\|u(t)\|_{\mathcal{X}_{a\sqrt{\gamma},\gamma}^{-1,\rho}},
\end{equation}
where
$$
C_{a,\gamma}
=
\left(
\frac{1}{e\gamma a(\sqrt{\gamma}-\gamma)}
\right)^{1/\gamma}.
$$
Combining \eqref{proofiii:eq12} and \eqref{proofiii:eq14}, we obtain
\begin{equation}\label{proofiii:eq15}
\|u(t)\|_{\mathcal{X}_{a\sqrt{\gamma},\gamma}^{-1,\rho}}
\geq \frac{\sqrt{\mu}}{C_{a,\gamma} 2^{\rho+4}}\frac{1}{\sqrt{T_a^*-t}},
\qquad \forall \,0\leq t<T_a^*.
\end{equation}
Hence
$$
\limsup_{t\nearrow T_a^*}\|u(t)\|_{\mathcal{X}_{a\sqrt{\gamma},\gamma}^{-1,\rho}}=+\infty.
$$
Suppose for contradiction that
$$
T_{a\sqrt{\gamma}}^*>T_a^*.
$$
Then the solution in $\mathcal{X}_{a\sqrt{\gamma},\gamma}^{-1,\rho}(\mathbb{R}^3)$
is continuous on an interval containing $T_a^*$.
Consequently,
$$
\sup_{0\leq t\leq T_a^*}
\|u(t)\|_{\mathcal{X}_{a\sqrt{\gamma},\gamma}^{-1,\rho}}
<\infty.
$$
However, \eqref{proofiii:eq15} implies that
$$
\lim_{t\nearrow T_a^*}
\|u(t)\|_{\mathcal{X}_{a\sqrt{\gamma},\gamma}^{-1,\rho}}
=+\infty,
$$
which is a contradiction. Therefore,
\begin{equation*}
T_{a\sqrt{\gamma}}^*\leq T_a^*.
\end{equation*}
Together with \eqref{proofiii:eq13}, this yields
\begin{equation*}
T_{a\sqrt{\gamma}}^*=T_a^*=T^*.
\end{equation*}
We now iterate the preceding argument. Since
$$
T_{a\sqrt{\gamma}}^*=T_a^*=T^*,
$$
we may apply Step~1 with $a\sqrt{\gamma}$ in place of $a$. We then obtain
$$
\|u(t)\|_{\mathcal{X}_{a\gamma^{3/2},\gamma}^{0,\rho+1}}
\geq
\frac{\sqrt{\mu}}{2^{\rho+4}}
\frac{1}{\sqrt{T^*-t}},
\qquad \forall \,0\leq t<T^*.
$$
Since
$$
a\gamma^{3/2}<a\gamma<a\sqrt{\gamma}
$$
and
$$
\mathcal{X}_{a\sqrt{\gamma},\gamma}^{-1,\rho}
\hookrightarrow
\mathcal{X}_{a\gamma,\gamma}^{-1,\rho},
$$
we have
$$
T_{a\sqrt{\gamma}}^*\leq T_{a\gamma}^*.
$$
Moreover, applying Lemma~\ref{lem:embedding} with
$$
a_1=a\gamma^{3/2},\qquad a_2=a\gamma,
$$
we obtain
$$
\|u(t)\|_{\mathcal{X}_{a\gamma^{3/2},\gamma}^{0,\rho+1}}
\leq
C\|u(t)\|_{\mathcal{X}_{a\gamma,\gamma}^{-1,\rho}}.
$$
Therefore,
$$
\lim_{t\nearrow T^*}
\|u(t)\|_{\mathcal{X}_{a\gamma,\gamma}^{-1,\rho}}
=+\infty,
$$
which implies, by the continuation criterion,
$$
T_{a\gamma}^*\leq T^*.
$$
Combining this with
$T_{a\sqrt{\gamma}}^*=T^*\leq T_{a\gamma}^*$,
we conclude that
$$
T_{a\gamma}^*=T_{a\sqrt{\gamma}}^*=T^*.
$$
Repeating the same argument, we obtain
\begin{equation*}
T_{a\gamma^{n/2}}^*=T_a^*=T^*,
\qquad n\in\mathbb{N}.
\end{equation*}
In particular,
\begin{equation}\label{proofiii:eq19}
T_{a\gamma^n}^*=T^*,
\qquad n\in\mathbb{N}.
\end{equation}
Applying Step~1 with $a\gamma^n$ in place of $a$ and using
\eqref{proofiii:eq19}, we obtain, for every $n\in\mathbb{N}$,
\begin{equation}\label{proofiii:eq20}
\|u(t)\|_{\mathcal{X}_{a\gamma^{n+1},\gamma}^{0,\rho+1}}
\geq \frac{\sqrt{\mu}}{2^{\rho+4} }\frac{1}{\sqrt{T^*-t}},
\qquad \forall \,0\leq t<T^*.
\end{equation}
Since $0<\gamma<1$, we have
$$
a\gamma^{n+1}\longrightarrow 0\qquad\text{as }n\longrightarrow\infty.
$$
Furthermore,
$$
\|u(t)\|_{\mathcal{X}_{a\gamma^{n+1},\gamma}^{0,\rho+1}}
=\int_{\mathbb{R}^3}(1+|\xi|^{\rho+1})e^{a\gamma^{n+1}|\xi|^\gamma}|\widehat u(t,\xi)|\,d\xi.
$$
For every fixed $\xi\in\mathbb{R}^3$,
$$
e^{a\gamma^{n+1}|\xi|^\gamma}\longrightarrow1.
$$
Moreover,
$$
(1+|\xi|^{\rho+1})e^{a\gamma^{n+1}|\xi|^\gamma}|\widehat u(t,\xi)|
\leq(1+|\xi|^{\rho+1})e^{a\gamma|\xi|^\gamma}|\widehat u(t,\xi)|.
$$
For each fixed $t<T^*$, the right-hand side belongs to $L^1(\mathbb{R}^3)$. Hence, 
by the dominated convergence theorem,
$$
\lim_{n\to\infty}\|u(t)\|_{\mathcal{X}_{a\gamma^{n+1},\gamma}^{0,\rho+1}}
=\|u(t)\|_{\mathcal{X}^{0,\rho+1}}.
$$
Passing to the limit as $n\to\infty$ in \eqref{proofiii:eq20}, we finally obtain
\begin{equation}\label{proofiii:final}
\|u(t)\|_{\mathcal{X}^{0,\rho+1}}
\geq\frac{\sqrt{\mu}}{2^{\rho+4} }\frac{1}{\sqrt{T^*-t}},\qquad \forall \,0\leq t<T^*.
\end{equation}
This completes the proof of assertion \emph{(iii)}.
 \subsection{Proof of Theorem~\ref{Bound} (iv)}
\noindent\textit{ Exponential lower bound in $\mathcal{X}_{a,\gamma}^{-1,\rho}$.}
 
We now derive a lower bound for the norm of the solution in the original
nonhomogeneous Lei--Lin--Gevrey space $\mathcal{X}_{a,\gamma}^{-1,\rho}$.

By the definition of the norm and the power-series expansion of the exponential 
function, we have
\begin{align}\nonumber 
\|u(t)\|_{\mathcal{X}_{a,\gamma}^{-1,\rho}}
&=\int_{\mathbb{R}^3}\left(|\xi|^{-1}+|\xi|^\rho\right)e^{a|\xi|^\gamma}|\widehat u(t,\xi)|
\,d\xi\\\nonumber
&=\sum_{k=0}^{\infty}\frac{a^k}{k!}\int_{\mathbb{R}^3}\left(|\xi|^{k\gamma-1}
+|\xi|^{k\gamma+\rho}\right)|\widehat u(t,\xi)|\,d\xi\\\label{proofiv:eq2}
&=\sum_{k=0}^{\infty}\frac{a^k}{k!}\left(\|u(t)\|_{\mathcal{X}^{k\gamma-1}}
+\|u(t)\|_{\mathcal{X}^{k\gamma+\rho}}\right).
\end{align}
\medskip
We now use the $L^2$ energy estimate. Assume in addition that $u^0\in L^2(\mathbb{R}^3)$. 
Taking the $L^2$ inner product of \eqref{NS} with $u$ and using $\operatorname{div}u=0$, we 
obtain
$$
\frac12\frac{d}{dt}\|u(t)\|_{L^2}^2
+\mu\|\nabla u(t)\|_{L^2}^2=0.
$$
Consequently,
\begin{equation*}
\|u(t)\|_{L^2}^2
+2\mu\int_0^t\|\nabla u(\tau)\|_{L^2}^2\,d\tau
\leq\|u^0\|_{L^2}^2,
\qquad \forall \,0\leq t<T^*.
\end{equation*}
In particular,
\begin{equation}\label{proofiv:L2}
\|u(t)\|_{L^2}\leq\|u^0\|_{L^2},
\qquad \forall \,0\leq t<T^*.
\end{equation}
By assertion \emph{(iii)}, we have
\begin{equation*}
\frac{\sqrt{\mu}}{2^{\rho+4}\sqrt{T^*-t}}
\leq\|u(t)\|_{\mathcal{X}^{0,\rho+1}}
=\|u(t)\|_{\mathcal{X}^{0}}
+\|u(t)\|_{\mathcal{X}^{\rho+1}}.
\end{equation*}
To derive the exponential lower bound, we first transfer the algebraic
lower bound for $\|u(t)\|_{\mathcal{X}^{0,\rho+1}}$ to the higher-order
Fourier norm $\|u(t)\|_{\mathcal{X}^{s}}$. The idea is to use the
interpolation inequalities in Lemmas \ref{lem:L2-X0} and \ref{lem:L2-rho} to estimate the
$\mathcal{X}^{0}$ and $\mathcal{X}^{\rho+1}$ components in terms of
$\|u(t)\|_{L^2}$ and $\|u(t)\|_{\mathcal{X}^{s}}$. To apply both
inequalities, fix
$$
s>\max\left\{\frac32,\rho+1\right\}.
$$
Then, by Lemmas \ref{lem:L2-X0} and \ref{lem:L2-rho}, we obtain
\begin{align}
\frac{\sqrt{\mu}}{2^{\rho+4}\sqrt{T^*-t}}
\leq 
C_s\|u(t)\|_{L^2}^{\frac{s}{s+\frac32}}
\|u(t)\|_{\mathcal{X}^{s}}^{\frac{\frac32}{s+\frac32}} +
C_{\rho,s}\|u(t)\|_{L^2}^{\frac{s-\rho-1}{s+\frac32}}
\|u(t)\|_{\mathcal{X}^{s}}^{\frac{\rho+\frac52}{s+\frac32}},
\label{proofiv:eq7}
\end{align}
where
$$
C_s=
\left(1+\frac{3}{2s}\right)
\left(\frac{2s}{3}\right)^{\frac{3}{2s+3}}
\left(\frac{4\pi}{3}\right)^{\frac{s}{2s+3}}
$$
and
\begin{align*}
C_{\rho,s}={}&
\left(1+\frac{\rho+\frac52}{s-\rho-1}\right)
\left(\frac{s-\rho-1}{\rho+\frac52}\right)^{
\frac{\rho+\frac52}{s+\frac32}}\left(\frac{4\pi}{2\rho+5}\right)^{
\frac{s-\rho-1}{2s+3}}.
\end{align*}
Using \eqref{proofiv:L2}, we deduce
\begin{align}
\frac{\sqrt{\mu}}{2^{\rho+4}\sqrt{T^*-t}}
\leq 
C_s\|u^0\|_{L^2}^{\frac{s}{s+\frac32}}
\|u(t)\|_{\mathcal{X}^{s}}^{\frac{\frac32}{s+\frac32}}+
C_{\rho,s}\|u^0\|_{L^2}^{\frac{s-\rho-1}{s+\frac32}}
\|u(t)\|_{\mathcal{X}^{s}}^{\frac{\rho+\frac52}{s+\frac32}}.
\label{proofiv:eq8}
\end{align}
Set
$$
M_{\rho,s}(u^0)
=
C_s\|u^0\|_{L^2}^{\frac{s}{s+\frac32}}
+
C_{\rho,s}\|u^0\|_{L^2}^{
\frac{s-\rho-1}{s+\frac32}}.
$$
Since the constants $C_s$ and $C_{\rho,s}$
are obtained by minimizing the corresponding
functions in Lemmas~\ref{lem:L2-X0}
and~\ref{lem:L2-rho}, they are bounded above
by the constants obtained by balancing the
two terms. Consequently,
\[
C_s
\leq
2\left(\frac{4\pi}{3}\right)^{\frac{s}{2s+3}}
\leq 2\sqrt{\frac{4\pi}{3}},
\]
and
\[
C_{\rho,s}
\leq
2\left(\frac{4\pi}{2\rho+5}\right)^{
\frac{s-\rho-1}{2s+3}}
\leq
2\max\left\{1,\sqrt{\frac{4\pi}{2\rho+5}}\right\}.
\]
Since both exponents of $\|u^0\|_{L^2}$ belong to $(0,1)$,
we obtain
$$
M_{\rho,s}(u^0)\leq M_\rho(u^0),
$$
where
\begin{align*}
M_\rho(u^0)
={}&2\left(
\sqrt{\frac{4\pi}{3}}
+\max\left\{1,\sqrt{\frac{4\pi}{2\rho+5}}\right\}
\right)\max\left\{1,\|u^0\|_{L^2}\right\}.
\end{align*}
In particular, $M_\rho(u^0)$ is independent of $s$.

It follows from \eqref{proofiv:eq8} that
\begin{equation}\label{proofiv:eq9}
\frac{\sqrt{\mu}}{2^{\rho+4}\sqrt{T^*-t}}
\leq M_\rho(u^0)
\max\left\{
\|u(t)\|_{\mathcal{X}^{s}}^{
\frac{\frac32}{s+\frac32}},
\,
\|u(t)\|_{\mathcal{X}^{s}}^{
\frac{\rho+\frac52}{s+\frac32}}
\right\}.
\end{equation}

Since $M_\rho(u^0)$ is independent of $s$ and
$$
\lim_{t\nearrow T^*}
\frac{\sqrt{\mu}}{2^{\rho+4}\sqrt{T^*-t}}
=+\infty,
$$
there exists $t_0\in[0,T^*)$, independent of $s$, such that
$$
\frac{\sqrt{\mu}}{2^{\rho+4}\sqrt{T^*-t}}
>M_\rho(u^0),
\qquad t_0\leq t<T^*.
$$
We claim that
$$
\|u(t)\|_{\mathcal{X}^{s}}>1,
\qquad t_0\leq t<T^*,
$$
for every $s>\max\{\frac32,\rho+1\}$.

Indeed, suppose for contradiction that
$\|u(t)\|_{\mathcal{X}^{s}}\leq1$
for some $s$ and $t\in[t_0,T^*)$.
Since both exponents in \eqref{proofiv:eq9}
are strictly positive, we have
$$
\max\left\{
\|u(t)\|_{\mathcal{X}^{s}}^{
\frac{\frac32}{s+\frac32}},
\,
\|u(t)\|_{\mathcal{X}^{s}}^{
\frac{\rho+\frac52}{s+\frac32}}
\right\}
\leq1.
$$
Therefore, \eqref{proofiv:eq9} implies
$$
\frac{\sqrt{\mu}}{2^{\rho+4}\sqrt{T^*-t}}
\leq M_\rho(u^0),
$$
which contradicts the choice of $t_0$.
Consequently,
$$
\|u(t)\|_{\mathcal{X}^{s}}>1,
\qquad t_0\leq t<T^*,
$$
for every $s>\max\{\frac32,\rho+1\}$.

Moreover, since $\rho\geq-1$, we have
$$
\frac{\rho+\frac52}{s+\frac32}
\geq\frac{\frac32}{s+\frac32}.
$$
Therefore,
\begin{equation*}
\frac{\sqrt{\mu}}{2^{\rho+4}\sqrt{T^*-t}}
\leq M_\rho(u^0)
\|u(t)\|_{\mathcal{X}^{s}}^{
\frac{\rho+\frac52}{s+\frac32}},
\qquad t_0\leq t<T^*.
\end{equation*}
Consequently,
\begin{equation}\label{proofiv:eq11}
\|u(t)\|_{\mathcal{X}^{s}}
\geq
\left(
\frac{\sqrt{\mu}}
{2^{\rho+4}M_\rho(u^0)}
\right)^{\frac{s+\frac32}{\rho+\frac52}}
\frac{1}{
(T^*-t)^{\frac{s+\frac32}{2\rho+5}}
},
\end{equation}
for every $s>\max\{\frac32,\rho+1\}$ and
$t_0\leq t<T^*$.

Let $k_0\in\mathbb{N}$ be chosen such that
$$
k_0\gamma-1>
\max\left\{\frac32,\rho+1\right\}.
$$
Taking $s=k\gamma-1$ in \eqref{proofiv:eq11},
we obtain, for every $k\geq k_0$,
\begin{equation}\label{proofiv:eq12}
\|u(t)\|_{\mathcal{X}^{k\gamma-1}}
\geq
\left(
\frac{\sqrt{\mu}}
{2^{\rho+4}M_\rho(u^0)}
\right)^{\frac{k\gamma+\frac12}{\rho+\frac52}}
\frac{1}{
(T^*-t)^{\frac{k\gamma+\frac12}{2\rho+5}}
},
\qquad t_0\leq t<T^*.
\end{equation}

Finally, the series representation \eqref{proofiv:eq2}
and the nonnegativity of its terms yield
\begin{equation}\label{proofiv:eq13}
\|u(t)\|_{\mathcal{X}_{a,\gamma}^{-1,\rho}}
\geq
\sum_{k=k_0}^{\infty}
\frac{a^k}{k!}
\|u(t)\|_{\mathcal{X}^{k\gamma-1}},
\qquad t_0\leq t<T^*.
\end{equation}
Combining \eqref{proofiv:eq12} and \eqref{proofiv:eq13}, we obtain
\begin{align}
\|u(t)\|_{\mathcal{X}_{a,\gamma}^{-1,\rho}}
\geq{}&
\sum_{k=k_0}^{\infty}\frac{a^k}{k!}
\left(
\frac{\sqrt{\mu}}{2^{\rho+4}M_\rho(u^0)}
\right)^{\frac{k\gamma+\frac12}{\rho+\frac52}}
(T^*-t)^{-\frac{k\gamma+\frac12}{2\rho+5}},
\qquad t_0\leq t<T^*.
\label{proofiv:eq14}
\end{align}
For simplicity, set
$$
A_{\mu,\rho}(u^0)
=
\frac{\sqrt{\mu}}{2^{\rho+4}M_\rho(u^0)}>0.
$$
Since
$$
\frac{k\gamma+\frac12}{\rho+\frac52}
=
\frac{2k\gamma+1}{2\rho+5},
$$
inequality \eqref{proofiv:eq14} becomes
\begin{align}
\|u(t)\|_{\mathcal{X}_{a,\gamma}^{-1,\rho}}
\geq{}&
A_{\mu,\rho}(u^0)^{\frac{1}{2\rho+5}}
(T^*-t)^{-\frac{1}{2(2\rho+5)}}
\sum_{k=k_0}^{\infty}\frac{1}{k!}
\left(
a A_{\mu,\rho}(u^0)^{\frac{2\gamma}{2\rho+5}}
(T^*-t)^{-\frac{\gamma}{2\rho+5}}
\right)^k.
\label{proofiv:eq15}
\end{align}
Define
$$
z(t)=
a A_{\mu,\rho}(u^0)^{\frac{2\gamma}{2\rho+5}}
(T^*-t)^{-\frac{\gamma}{2\rho+5}}.
$$

Since $a>0$, $0<\gamma<1$, and $\rho\geq-1$,
we have
$$
\lim_{t\nearrow T^*}z(t)=+\infty.
$$
Moreover, the exponential series gives
$$
\sum_{k=k_0}^{\infty}\frac{z(t)^k}{k!}
=
e^{z(t)}
-
\sum_{k=0}^{k_0-1}\frac{z(t)^k}{k!}.
$$
Since
$$
\lim_{z\to+\infty}
e^{-z}\sum_{k=0}^{k_0-1}\frac{z^k}{k!}=0,
$$
there exists $t_1\in[t_0,T^*)$ such that
\begin{equation}\label{proofiv:eq16}
\sum_{k=k_0}^{\infty}\frac{z(t)^k}{k!}
\geq \frac12 e^{z(t)},
\qquad t_1\leq t<T^*.
\end{equation}
Combining \eqref{proofiv:eq15} and \eqref{proofiv:eq16}, we finally obtain
\begin{equation*}
\begin{aligned}
\|u(t)\|_{\mathcal{X}_{a,\gamma}^{-1,\rho}}
\geq{}&
\frac{A_{\mu,\rho}(u^0)^{\frac{1}{2\rho+5}}}{2(T^*-t)^{\frac{1}{2(2\rho+5)}}}
\exp\left(
\frac{a A_{\mu,\rho}(u^0)^{\frac{2\gamma}{2\rho+5}}}{(T^*-t)^{\frac{\gamma}{2\rho+5}}}\right).
\end{aligned}
\end{equation*}
This estimate holds for every $t\in[t_1,T^*)$, where
$$
A_{\mu,\rho}(u^0)
=
\frac{\sqrt{\mu}}{2^{\rho+4}M_\rho(u^0)}
$$
and
\begin{align*}
M_\rho(u^0)
={}&
2\left(
\sqrt{\frac{4\pi}{3}}
+
\max\left\{
1,\sqrt{\frac{4\pi}{2\rho+5}}
\right\}
\right)\times
\max\left\{1,\|u^0\|_{L^2}\right\}.
\end{align*}

This establishes the exponential lower bound in the nonhomogeneous Lei--Lin--Gevrey space
$\mathcal{X}_{a,\gamma}^{-1,\rho}(\mathbb{R}^3)$ and completes the proof of assertion 
\emph{(iv)}.



\begin{thebibliography}{100}

\bibitem{BCD}
H. Bahouri, J.-Y. Chemin and R. Danchin,
\textit{Fourier Analysis and Nonlinear Partial Differential Equations},
Grundlehren der mathematischen Wissenschaften, Vol. 343,
Springer, Berlin, 2011.

\bibitem{L34}
J. Leray,
\textit{Sur le mouvement d'un liquide visqueux emplissant l'espace},
Acta Math., 63 (1934), 193--248.


\bibitem{FK64}
H. Fujita and T. Kato,
\textit{On the Navier--Stokes initial value problem. I},
Arch. Rational Mech. Anal., 16 (1964), 269--315.


\bibitem{P59} G. Prodi,
\textit{Un teorema di unicità per le equazioni di Navier--Stokes},
Ann. Mat. Pura Appl., 48 (1959), 173--182.

\bibitem{S62} J. Serrin,
\textit{On the interior regularity of weak solutions of the
Navier--Stokes equations},
Arch. Rational Mech. Anal., 9 (1962), 187--195.

\bibitem{ESS03} L. Escauriaza, G. Seregin and V. \v{S}ver\'ak,
\textit{$L_{3,\infty}$-solutions of Navier--Stokes equations
and backward uniqueness},
Russian Math. Surveys, 58 (2003), 211--250.

\bibitem{B10} J. Benameur,
\textit{On the blow-up criterion of 3D Navier--Stokes equations},
Journal of Mathematical Analysis and Applications, 371 (2010), 719--727.
 
\bibitem{FT89} C. Foias and R. Temam,
\textit{Gevrey class regularity for the solutions of the Navier--Stokes equations},
Journal of Functional Analysis, 87 (1989), 359--369.

\bibitem{B14} J. Benameur,
\textit{On the exponential type explosion of Navier--Stokes equations},
 Nonlinear Analysis: Theory, Methods and Applications, 103 (2014), 87--97.
 
 
\bibitem{BJ16} J. Benameur and L. Jlali, 
\textit{On the Blow-up Criterion of 3D-NSE in Sobolev--Gevrey Spaces},
 J. Math. Fluid Mech. 18, 805--822 (2016).
 
\bibitem{LL11} Z. Lei and F.-H. Lin,
\textit{Global mild solutions of Navier--Stokes equations},
Communications on Pure and Applied Mathematics, 64 (2011), 1297--1304. 

\bibitem{B15} J. Benameur,
\textit{Long time decay to the Lei--Lin solution of 3D Navier--Stokes equations},
Journal of Mathematical Analysis and Applications, 422 (2015), 424--434. 

\bibitem{SB20} R. Selmi and J. Benameur,
\textit{Study of the blow up of the maximal solution to the three-dimensional 
magnetohydrodynamic system in Lei--Lin--Gevrey spaces},
International Journal of Analysis and Applications, 18 (2020), 421--438.


\bibitem{L25}
L. Jlali,
\textit{On the exponential type explosion for solution of
3D modified critical homogeneous convective
Brinkman--Forchheimer equation},
Discrete Contin. Dyn. Syst. Ser. S,
doi:10.3934/dcdss.2025003.


\bibitem{LI25} L. Jlali and I. Alazman,
\textit{ Symmetry and Blow-Up for 3D Modified CBF Equations in Sobolev--Gevrey Spaces},
 Symmetry. 2025; 17(11):1877.

\bibitem{JL21} L. Jlali, \textit{Long time decay for 3D Navier-Stokes equations in Fourier-Lei-Lin spaces}, Open Mathematics, vol. 19, 1 (2021), 898-908.



\bibitem{JL26}
L. Jlali,
\textit{Global well-posedness of 3D Navier--Stokes equations
in Lei--Lin--Gevrey spaces},
Manuscript submitted for publication, 2026.


 

\end{thebibliography}
\end{document}